\documentclass[reqno]{amsart}

\usepackage{amsmath,amsfonts,amssymb,amsthm}
\usepackage{enumitem,physics,cite,color,setspace}
\usepackage{tikz}
\usepackage{subcaption}
\usepackage{hyperref}

\numberwithin{equation}{section}
\allowdisplaybreaks
\makeatletter
\def\subsection{\@startsection{subsection}{2}%
  \z@{.5\baselineskip}%
  {.5\baselineskip}%
  {\normalfont\centering\scshape}%
}
\makeatother

\newtheorem{theorem}{Theorem}[section]
\newtheorem{lemma}{Lemma}[section]
\newtheorem{cor}{Corollary}[theorem]

\newtheorem{definition}{Definition}[section]
\newtheorem{remark}{Remark}[section]

\newcommand{\e}{\mathrm{e}}
\newcommand{\Srec}{\mathcal{S}}      
\newcommand{\Trec}{\mathcal{T}}      

\title[Branch points and natural boundaries of solutions of FDEs]{Branch points and natural boundaries of solutions of nonlinear functional differential equations}
\author[Techheang Meng]{Techheang Meng$^*$}
\address{$^*$Department of Mathematics, China University of Mining and Technology-Beijing, Beijing 100083, P. R. China}
\email{$^*$mengtechheangbbb@yahoo.com}
\subjclass[2020]{30D05, 30D35}
\keywords{Functional differential equations, Nevanlinna theory, attracting fixed points, branch points, natural boundary}

\newcommand{\figqDEOne}{
\begin{figure}[htbp]
    \centering

\begin{tikzpicture}[x=0.75pt,y=0.75pt,yscale=-1,xscale=1]

\draw [color={rgb, 255:red, 245; green, 166; blue, 35 }  ,draw opacity=1 ]   (226.3,140.54) -- (300.67,140.54) ;
\draw [shift={(300.67,140.54)}, rotate = 0] [color={rgb, 255:red, 245; green, 166; blue, 35 }  ,draw opacity=1 ][fill={rgb, 255:red, 245; green, 166; blue, 35 }  ,fill opacity=1 ][line width=0.75]      (0, 0) circle [x radius= 2.01, y radius= 2.01]   ;
\draw [shift={(226.3,140.54)}, rotate = 0] [color={rgb, 255:red, 245; green, 166; blue, 35 }  ,draw opacity=1 ][fill={rgb, 255:red, 245; green, 166; blue, 35 }  ,fill opacity=1 ][line width=0.75]      (0, 0) circle [x radius= 2.01, y radius= 2.01]   ;
\draw [color={rgb, 255:red, 245; green, 166; blue, 35 }  ,draw opacity=1 ]   (300.67,140.54) -- (375.03,140.54) ;
\draw [shift={(375.03,140.54)}, rotate = 0] [color={rgb, 255:red, 245; green, 166; blue, 35 }  ,draw opacity=1 ][fill={rgb, 255:red, 245; green, 166; blue, 35 }  ,fill opacity=1 ][line width=0.75]      (0, 0) circle [x radius= 2.01, y radius= 2.01]   ;
\draw [shift={(300.67,140.54)}, rotate = 0] [color={rgb, 255:red, 245; green, 166; blue, 35 }  ,draw opacity=1 ][fill={rgb, 255:red, 245; green, 166; blue, 35 }  ,fill opacity=1 ][line width=0.75]      (0, 0) circle [x radius= 2.01, y radius= 2.01]   ;
\draw [color={rgb, 255:red, 245; green, 166; blue, 35 }  ,draw opacity=1 ]   (375.03,140.54) -- (449.4,140.54) ;
\draw [shift={(449.4,140.54)}, rotate = 0] [color={rgb, 255:red, 245; green, 166; blue, 35 }  ,draw opacity=1 ][fill={rgb, 255:red, 245; green, 166; blue, 35 }  ,fill opacity=1 ][line width=0.75]      (0, 0) circle [x radius= 2.01, y radius= 2.01]   ;
\draw [shift={(375.03,140.54)}, rotate = 0] [color={rgb, 255:red, 245; green, 166; blue, 35 }  ,draw opacity=1 ][fill={rgb, 255:red, 245; green, 166; blue, 35 }  ,fill opacity=1 ][line width=0.75]      (0, 0) circle [x radius= 2.01, y radius= 2.01]   ;

\draw [color={rgb, 255:red, 139; green, 87; blue, 42 }  ,draw opacity=1 ]   (226.3,163.59) -- (300.67,163.59) ;
\draw [shift={(300.67,163.59)}, rotate = 0] [color={rgb, 255:red, 139; green, 87; blue, 42 }  ,draw opacity=1 ][fill={rgb, 255:red, 139; green, 87; blue, 42 }  ,fill opacity=1 ][line width=0.75]      (0, 0) circle [x radius= 2.01, y radius= 2.01]   ;
\draw [shift={(226.3,163.59)}, rotate = 0] [color={rgb, 255:red, 139; green, 87; blue, 42 }  ,draw opacity=1 ][fill={rgb, 255:red, 139; green, 87; blue, 42 }  ,fill opacity=1 ][line width=0.75]      (0, 0) circle [x radius= 2.01, y radius= 2.01]   ;
\draw [color={rgb, 255:red, 139; green, 87; blue, 42 }  ,draw opacity=1 ]   (300.67,163.59) -- (375.03,163.59) ;
\draw [shift={(375.03,163.59)}, rotate = 0] [color={rgb, 255:red, 139; green, 87; blue, 42 }  ,draw opacity=1 ][fill={rgb, 255:red, 139; green, 87; blue, 42 }  ,fill opacity=1 ][line width=0.75]      (0, 0) circle [x radius= 2.01, y radius= 2.01]   ;
\draw [shift={(300.67,163.59)}, rotate = 0] [color={rgb, 255:red, 139; green, 87; blue, 42 }  ,draw opacity=1 ][fill={rgb, 255:red, 139; green, 87; blue, 42 }  ,fill opacity=1 ][line width=0.75]      (0, 0) circle [x radius= 2.01, y radius= 2.01]   ;
\draw [color={rgb, 255:red, 139; green, 87; blue, 42 }  ,draw opacity=1 ]   (375.03,163.59) -- (449.4,163.59) ;
\draw [shift={(449.4,163.59)}, rotate = 0] [color={rgb, 255:red, 139; green, 87; blue, 42 }  ,draw opacity=1 ][fill={rgb, 255:red, 139; green, 87; blue, 42 }  ,fill opacity=1 ][line width=0.75]      (0, 0) circle [x radius= 2.01, y radius= 2.01]   ;
\draw [shift={(375.03,163.59)}, rotate = 0] [color={rgb, 255:red, 139; green, 87; blue, 42 }  ,draw opacity=1 ][fill={rgb, 255:red, 139; green, 87; blue, 42 }  ,fill opacity=1 ][line width=0.75]      (0, 0) circle [x radius= 2.01, y radius= 2.01]   ;

\draw [color={rgb, 255:red, 65; green, 117; blue, 5 }  ,draw opacity=1 ]   (226.3,209.69) -- (300.67,209.69) ;
\draw [shift={(300.67,209.69)}, rotate = 0] [color={rgb, 255:red, 65; green, 117; blue, 5 }  ,draw opacity=1 ][fill={rgb, 255:red, 65; green, 117; blue, 5 }  ,fill opacity=1 ][line width=0.75]      (0, 0) circle [x radius= 2.01, y radius= 2.01]   ;
\draw [shift={(226.3,209.69)}, rotate = 0] [color={rgb, 255:red, 65; green, 117; blue, 5 }  ,draw opacity=1 ][fill={rgb, 255:red, 65; green, 117; blue, 5 }  ,fill opacity=1 ][line width=0.75]      (0, 0) circle [x radius= 2.01, y radius= 2.01]   ;
\draw [color={rgb, 255:red, 65; green, 117; blue, 5 }  ,draw opacity=1 ]   (300.67,209.69) -- (375.03,209.69) ;
\draw [shift={(375.03,209.69)}, rotate = 0] [color={rgb, 255:red, 65; green, 117; blue, 5 }  ,draw opacity=1 ][fill={rgb, 255:red, 65; green, 117; blue, 5 }  ,fill opacity=1 ][line width=0.75]      (0, 0) circle [x radius= 2.01, y radius= 2.01]   ;
\draw [shift={(300.67,209.69)}, rotate = 0] [color={rgb, 255:red, 65; green, 117; blue, 5 }  ,draw opacity=1 ][fill={rgb, 255:red, 65; green, 117; blue, 5 }  ,fill opacity=1 ][line width=0.75]      (0, 0) circle [x radius= 2.01, y radius= 2.01]   ;
\draw [color={rgb, 255:red, 65; green, 117; blue, 5 }  ,draw opacity=1 ]   (375.03,209.69) -- (449.4,209.69) ;
\draw [shift={(449.4,209.69)}, rotate = 0] [color={rgb, 255:red, 65; green, 117; blue, 5 }  ,draw opacity=1 ][fill={rgb, 255:red, 65; green, 117; blue, 5 }  ,fill opacity=1 ][line width=0.75]      (0, 0) circle [x radius= 2.01, y radius= 2.01]   ;
\draw [shift={(375.03,209.69)}, rotate = 0] [color={rgb, 255:red, 65; green, 117; blue, 5 }  ,draw opacity=1 ][fill={rgb, 255:red, 65; green, 117; blue, 5 }  ,fill opacity=1 ][line width=0.75]      (0, 0) circle [x radius= 2.01, y radius= 2.01]   ;

\draw [color={rgb, 255:red, 248; green, 231; blue, 28 }  ,draw opacity=1 ]   (226.3,94.44) -- (300.67,94.44) ;
\draw [shift={(300.67,94.44)}, rotate = 0] [color={rgb, 255:red, 248; green, 231; blue, 28 }  ,draw opacity=1 ][fill={rgb, 255:red, 248; green, 231; blue, 28 }  ,fill opacity=1 ][line width=0.75]      (0, 0) circle [x radius= 2.01, y radius= 2.01]   ;
\draw [shift={(226.3,94.44)}, rotate = 0] [color={rgb, 255:red, 248; green, 231; blue, 28 }  ,draw opacity=1 ][fill={rgb, 255:red, 248; green, 231; blue, 28 }  ,fill opacity=1 ][line width=0.75]      (0, 0) circle [x radius= 2.01, y radius= 2.01]   ;
\draw [color={rgb, 255:red, 248; green, 231; blue, 28 }  ,draw opacity=1 ]   (300.67,94.44) -- (375.03,94.44) ;
\draw [shift={(375.03,94.44)}, rotate = 0] [color={rgb, 255:red, 248; green, 231; blue, 28 }  ,draw opacity=1 ][fill={rgb, 255:red, 248; green, 231; blue, 28 }  ,fill opacity=1 ][line width=0.75]      (0, 0) circle [x radius= 2.01, y radius= 2.01]   ;
\draw [shift={(300.67,94.44)}, rotate = 0] [color={rgb, 255:red, 248; green, 231; blue, 28 }  ,draw opacity=1 ][fill={rgb, 255:red, 248; green, 231; blue, 28 }  ,fill opacity=1 ][line width=0.75]      (0, 0) circle [x radius= 2.01, y radius= 2.01]   ;
\draw [color={rgb, 255:red, 248; green, 231; blue, 28 }  ,draw opacity=1 ]   (375.03,94.44) -- (449.4,94.44) ;
\draw [shift={(449.4,94.44)}, rotate = 0] [color={rgb, 255:red, 248; green, 231; blue, 28 }  ,draw opacity=1 ][fill={rgb, 255:red, 248; green, 231; blue, 28 }  ,fill opacity=1 ][line width=0.75]      (0, 0) circle [x radius= 2.01, y radius= 2.01]   ;
\draw [shift={(375.03,94.44)}, rotate = 0] [color={rgb, 255:red, 248; green, 231; blue, 28 }  ,draw opacity=1 ][fill={rgb, 255:red, 248; green, 231; blue, 28 }  ,fill opacity=1 ][line width=0.75]      (0, 0) circle [x radius= 2.01, y radius= 2.01]   ;

\draw [color={rgb, 255:red, 208; green, 2; blue, 27 }  ,draw opacity=1 ]   (226.3,117.49) -- (300.67,117.49) ;
\draw [shift={(300.67,117.49)}, rotate = 0] [color={rgb, 255:red, 208; green, 2; blue, 27 }  ,draw opacity=1 ][fill={rgb, 255:red, 208; green, 2; blue, 27 }  ,fill opacity=1 ][line width=0.75]      (0, 0) circle [x radius= 2.01, y radius= 2.01]   ;
\draw [shift={(226.3,117.49)}, rotate = 0] [color={rgb, 255:red, 208; green, 2; blue, 27 }  ,draw opacity=1 ][fill={rgb, 255:red, 208; green, 2; blue, 27 }  ,fill opacity=1 ][line width=0.75]      (0, 0) circle [x radius= 2.01, y radius= 2.01]   ;
\draw [color={rgb, 255:red, 208; green, 2; blue, 27 }  ,draw opacity=1 ]   (300.67,117.49) -- (375.03,117.49) ;
\draw [shift={(375.03,117.49)}, rotate = 0] [color={rgb, 255:red, 208; green, 2; blue, 27 }  ,draw opacity=1 ][fill={rgb, 255:red, 208; green, 2; blue, 27 }  ,fill opacity=1 ][line width=0.75]      (0, 0) circle [x radius= 2.01, y radius= 2.01]   ;
\draw [shift={(300.67,117.49)}, rotate = 0] [color={rgb, 255:red, 208; green, 2; blue, 27 }  ,draw opacity=1 ][fill={rgb, 255:red, 208; green, 2; blue, 27 }  ,fill opacity=1 ][line width=0.75]      (0, 0) circle [x radius= 2.01, y radius= 2.01]   ;
\draw [color={rgb, 255:red, 208; green, 2; blue, 27 }  ,draw opacity=1 ]   (375.03,117.49) -- (449.4,117.49) ;
\draw [shift={(449.4,117.49)}, rotate = 0] [color={rgb, 255:red, 208; green, 2; blue, 27 }  ,draw opacity=1 ][fill={rgb, 255:red, 208; green, 2; blue, 27 }  ,fill opacity=1 ][line width=0.75]      (0, 0) circle [x radius= 2.01, y radius= 2.01]   ;
\draw [shift={(375.03,117.49)}, rotate = 0] [color={rgb, 255:red, 208; green, 2; blue, 27 }  ,draw opacity=1 ][fill={rgb, 255:red, 208; green, 2; blue, 27 }  ,fill opacity=1 ][line width=0.75]      (0, 0) circle [x radius= 2.01, y radius= 2.01]   ;

\draw [color={rgb, 255:red, 184; green, 233; blue, 134 }  ,draw opacity=1 ]   (226.3,255.78) -- (300.67,255.78) ;
\draw [shift={(300.67,255.78)}, rotate = 0] [color={rgb, 255:red, 184; green, 233; blue, 134 }  ,draw opacity=1 ][fill={rgb, 255:red, 184; green, 233; blue, 134 }  ,fill opacity=1 ][line width=0.75]      (0, 0) circle [x radius= 2.01, y radius= 2.01]   ;
\draw [shift={(226.3,255.78)}, rotate = 0] [color={rgb, 255:red, 184; green, 233; blue, 134 }  ,draw opacity=1 ][fill={rgb, 255:red, 184; green, 233; blue, 134 }  ,fill opacity=1 ][line width=0.75]      (0, 0) circle [x radius= 2.01, y radius= 2.01]   ;
\draw [color={rgb, 255:red, 184; green, 233; blue, 134 }  ,draw opacity=1 ]   (300.67,255.78) -- (375.03,255.78) ;
\draw [shift={(375.03,255.78)}, rotate = 0] [color={rgb, 255:red, 184; green, 233; blue, 134 }  ,draw opacity=1 ][fill={rgb, 255:red, 184; green, 233; blue, 134 }  ,fill opacity=1 ][line width=0.75]      (0, 0) circle [x radius= 2.01, y radius= 2.01]   ;
\draw [shift={(300.67,255.78)}, rotate = 0] [color={rgb, 255:red, 184; green, 233; blue, 134 }  ,draw opacity=1 ][fill={rgb, 255:red, 184; green, 233; blue, 134 }  ,fill opacity=1 ][line width=0.75]      (0, 0) circle [x radius= 2.01, y radius= 2.01]   ;
\draw [color={rgb, 255:red, 184; green, 233; blue, 134 }  ,draw opacity=1 ]   (375.03,255.78) -- (449.4,255.78) ;
\draw [shift={(449.4,255.78)}, rotate = 0] [color={rgb, 255:red, 184; green, 233; blue, 134 }  ,draw opacity=1 ][fill={rgb, 255:red, 184; green, 233; blue, 134 }  ,fill opacity=1 ][line width=0.75]      (0, 0) circle [x radius= 2.01, y radius= 2.01]   ;
\draw [shift={(375.03,255.78)}, rotate = 0] [color={rgb, 255:red, 184; green, 233; blue, 134 }  ,draw opacity=1 ][fill={rgb, 255:red, 184; green, 233; blue, 134 }  ,fill opacity=1 ][line width=0.75]      (0, 0) circle [x radius= 2.01, y radius= 2.01]   ;

\draw [color={rgb, 255:red, 144; green, 19; blue, 254 }  ,draw opacity=1 ]   (226.3,232.74) -- (300.67,232.74) ;
\draw [shift={(300.67,232.74)}, rotate = 0] [color={rgb, 255:red, 144; green, 19; blue, 254 }  ,draw opacity=1 ][fill={rgb, 255:red, 144; green, 19; blue, 254 }  ,fill opacity=1 ][line width=0.75]      (0, 0) circle [x radius= 2.01, y radius= 2.01]   ;
\draw [shift={(226.3,232.74)}, rotate = 0] [color={rgb, 255:red, 144; green, 19; blue, 254 }  ,draw opacity=1 ][fill={rgb, 255:red, 144; green, 19; blue, 254 }  ,fill opacity=1 ][line width=0.75]      (0, 0) circle [x radius= 2.01, y radius= 2.01]   ;
\draw [color={rgb, 255:red, 144; green, 19; blue, 254 }  ,draw opacity=1 ]   (300.67,232.74) -- (375.03,232.74) ;
\draw [shift={(375.03,232.74)}, rotate = 0] [color={rgb, 255:red, 144; green, 19; blue, 254 }  ,draw opacity=1 ][fill={rgb, 255:red, 144; green, 19; blue, 254 }  ,fill opacity=1 ][line width=0.75]      (0, 0) circle [x radius= 2.01, y radius= 2.01]   ;
\draw [shift={(300.67,232.74)}, rotate = 0] [color={rgb, 255:red, 144; green, 19; blue, 254 }  ,draw opacity=1 ][fill={rgb, 255:red, 144; green, 19; blue, 254 }  ,fill opacity=1 ][line width=0.75]      (0, 0) circle [x radius= 2.01, y radius= 2.01]   ;
\draw [color={rgb, 255:red, 144; green, 19; blue, 254 }  ,draw opacity=1 ]   (375.03,232.74) -- (449.4,232.74) ;
\draw [shift={(449.4,232.74)}, rotate = 0] [color={rgb, 255:red, 144; green, 19; blue, 254 }  ,draw opacity=1 ][fill={rgb, 255:red, 144; green, 19; blue, 254 }  ,fill opacity=1 ][line width=0.75]      (0, 0) circle [x radius= 2.01, y radius= 2.01]   ;
\draw [shift={(375.03,232.74)}, rotate = 0] [color={rgb, 255:red, 144; green, 19; blue, 254 }  ,draw opacity=1 ][fill={rgb, 255:red, 144; green, 19; blue, 254 }  ,fill opacity=1 ][line width=0.75]      (0, 0) circle [x radius= 2.01, y radius= 2.01]   ;

\draw [color={rgb, 255:red, 74; green, 144; blue, 226 }  ,draw opacity=1 ]   (226.3,186.64) -- (300.67,186.64) ;
\draw [shift={(300.67,186.64)}, rotate = 0] [color={rgb, 255:red, 74; green, 144; blue, 226 }  ,draw opacity=1 ][fill={rgb, 255:red, 74; green, 144; blue, 226 }  ,fill opacity=1 ][line width=0.75]      (0, 0) circle [x radius= 2.01, y radius= 2.01]   ;
\draw [shift={(226.3,186.64)}, rotate = 0] [color={rgb, 255:red, 74; green, 144; blue, 226 }  ,draw opacity=1 ][fill={rgb, 255:red, 74; green, 144; blue, 226 }  ,fill opacity=1 ][line width=0.75]      (0, 0) circle [x radius= 2.01, y radius= 2.01]   ;
\draw [color={rgb, 255:red, 74; green, 144; blue, 226 }  ,draw opacity=1 ]   (300.67,186.64) -- (375.03,186.64) ;
\draw [shift={(375.03,186.64)}, rotate = 0] [color={rgb, 255:red, 74; green, 144; blue, 226 }  ,draw opacity=1 ][fill={rgb, 255:red, 74; green, 144; blue, 226 }  ,fill opacity=1 ][line width=0.75]      (0, 0) circle [x radius= 2.01, y radius= 2.01]   ;
\draw [shift={(300.67,186.64)}, rotate = 0] [color={rgb, 255:red, 74; green, 144; blue, 226 }  ,draw opacity=1 ][fill={rgb, 255:red, 74; green, 144; blue, 226 }  ,fill opacity=1 ][line width=0.75]      (0, 0) circle [x radius= 2.01, y radius= 2.01]   ;
\draw [color={rgb, 255:red, 74; green, 144; blue, 226 }  ,draw opacity=1 ]   (375.03,186.64) -- (449.4,186.64) ;
\draw [shift={(449.4,186.64)}, rotate = 0] [color={rgb, 255:red, 74; green, 144; blue, 226 }  ,draw opacity=1 ][fill={rgb, 255:red, 74; green, 144; blue, 226 }  ,fill opacity=1 ][line width=0.75]      (0, 0) circle [x radius= 2.01, y radius= 2.01]   ;
\draw [shift={(375.03,186.64)}, rotate = 0] [color={rgb, 255:red, 74; green, 144; blue, 226 }  ,draw opacity=1 ][fill={rgb, 255:red, 74; green, 144; blue, 226 }  ,fill opacity=1 ][line width=0.75]      (0, 0) circle [x radius= 2.01, y radius= 2.01]   ;

\draw    (300.67,94.44) -- (300.67,117.49) ;
\draw    (300.67,140.54) -- (300.67,163.59) ;
\draw    (300.67,186.64) -- (300.67,209.69) ;
\draw    (300.67,232.73) -- (300.67,255.78) ;
\draw    (375.03,94.44) -- (375.03,117.49) ;
\draw    (375.03,117.49) -- (375.03,140.54) ;
\draw    (375.03,140.54) -- (375.03,163.59) ;
\draw    (375.03,186.64) -- (375.03,209.69) ;
\draw    (375.03,209.69) -- (375.03,232.74) ;
\draw    (375.03,232.74) -- (375.03,255.79) ;
\draw    (449.4,94.44) -- (449.4,117.49) ;
\draw    (449.4,117.49) -- (449.4,140.54) ;
\draw    (449.4,140.54) -- (449.4,163.59) ;
\draw    (449.4,163.59) -- (449.4,186.64) ;
\draw    (449.4,186.64) -- (449.4,209.69) ;
\draw    (449.4,209.69) -- (449.4,232.74) ;
\draw    (449.4,232.73) -- (449.4,255.78) ;

\draw (194.11,89.58) node [anchor=north west][inner sep=0.75pt]  [font=\scriptsize,color={rgb, 255:red, 0; green, 0; blue, 0 }  ,opacity=1 ] [align=left] {$\displaystyle y_{0}$};
\draw (194.11,111.87) node [anchor=north west][inner sep=0.75pt]  [font=\scriptsize,color={rgb, 255:red, 0; green, 0; blue, 0 }  ,opacity=1 ] [align=left] {$\displaystyle y_{1}$};
\draw (194.11,156.45) node [anchor=north west][inner sep=0.75pt]  [font=\scriptsize,color={rgb, 255:red, 0; green, 0; blue, 0 }  ,opacity=1 ] [align=left] {$\displaystyle y_{11}$};
\draw (194.11,134.16) node [anchor=north west][inner sep=0.75pt]  [font=\scriptsize,color={rgb, 255:red, 0; green, 0; blue, 0 }  ,opacity=1 ] [align=left] {$\displaystyle y_{10}$};
\draw (194.11,178.74) node [anchor=north west][inner sep=0.75pt]  [font=\scriptsize,color={rgb, 255:red, 0; green, 0; blue, 0 }  ,opacity=1 ] [align=left] {$\displaystyle y_{100}$};
\draw (194.11,201.03) node [anchor=north west][inner sep=0.75pt]  [font=\scriptsize,color={rgb, 255:red, 0; green, 0; blue, 0 }  ,opacity=1 ] [align=left] {$\displaystyle y_{101}$};
\draw (194.11,223.32) node [anchor=north west][inner sep=0.75pt]  [font=\scriptsize,color={rgb, 255:red, 0; green, 0; blue, 0 }  ,opacity=1 ] [align=left] {$\displaystyle y_{110}$};
\draw (194.11,245.58) node [anchor=north west][inner sep=0.75pt]  [font=\scriptsize,color={rgb, 255:red, 0; green, 0; blue, 0 }  ,opacity=1 ] [align=left] {$\displaystyle y_{111}$};
\draw (221.44,55.41) node [anchor=north west][inner sep=0.75pt]  [font=\scriptsize,color={rgb, 255:red, 0; green, 0; blue, 0 }  ,opacity=1 ] [align=left] {$\displaystyle z_{0} /q$};
\draw (300,55.41) node [anchor=north west][inner sep=0.75pt]  [font=\scriptsize,color={rgb, 255:red, 0; green, 0; blue, 0 }  ,opacity=1 ] [align=left] {$\displaystyle z_{0}$};
\draw (365.56,55.41) node [anchor=north west][inner sep=0.75pt]  [font=\scriptsize,color={rgb, 255:red, 0; green, 0; blue, 0 }  ,opacity=1 ] [align=left] {$\displaystyle z_{0} q$};
\draw (436.11,54.91) node [anchor=north west][inner sep=0.75pt]  [font=\scriptsize,color={rgb, 255:red, 0; green, 0; blue, 0 }  ,opacity=1 ] [align=left] {$\displaystyle z_{0} q^{2}$};

\end{tikzpicture}
\caption{Branch point pattern of the first three generation sheets}
\label{fig:qde:1}
Here, the length of the indices denote the number of the corresponding generation sheets. The vertical lines indicate which sheets glue with each other, but not the order of how they glue.
\end{figure}
}

\begin{document}

\begin{abstract}
We study a special solution of some nonlinear first-order functional differential equations (FDEs) near a fixed point, which admits a pole at the fixed point. The existence of such solutions will be proved, and we will see that these special solutions can be analytically continued either to a single-valued function or to a multivalued function on an infinite-sheeted Riemann surface with a natural boundary. From the existence of one singularity, we can describe the structure of the singularities using the FDEs. We will use various tools, including Nevanlinna theory of composite functions and Nevanlinna theory on the complex plane and on the unit disk, to prove our results.

\end{abstract}

\maketitle

\section{Introduction}
\label{sec:intro}

Functional differential equations are in general not well-posed; in other words, the existence and uniqueness of solutions are not guaranteed \cite{hale1977}. However, near a fixed point of the argument of the functional term, there have been classical works of Koenigs \cite{koenigs:84}, B\"ottcher \cite{boettcher1898beitraege}, Birkhoff \cite{birkhoff1911general}, and Birkhoff et al.~\cite{birkhofftrjitzinsky1933analytic,birkhoffguenther1941canonical} for purely functional equations. In the case of FDEs, a similar analysis was done by Oberg \cite{oberg1971local} and Kato and McLeod \cite{kato1971functional}, especially near an attracting fixed point of the argument function. Here, a fixed point $t_0$ of an entire function $g$ is a point satisfying $g(t_0)=t_0$. It is called attracting if $0<|g'(t_0)|<1$, superattracting if $g'(t_0)=0$, repelling if $|g'(t_0)|>1$, rationally neutral if $g'(t_0)$ is a root of unity, and irrationally neutral otherwise. 

In \cite{mahler1981special}, Mahler studied the functional equation
\begin{equation}\label{eq:mahler}
   Y(w^2)=Y(w)^2+c,
\end{equation}
where\footnote{A discussion of the case $c\in\mathbb{C}$ can be found in \cite[§5.2.4]{meng2026application}} $c>0$.
By imposing that a solution $Y(w)=\frac{1}{w}+\sum_{k\geq0}a_kw^k$ has a pole at $w=0$ (a fixed point of $w^2$), he showed that, depending on the value of $c$, $Y$ is either a single-valued function or a multivalued function on an infinite-sheeted Riemann surface. Both cases admit the unit circle as a natural boundary. Furthermore, in the multivalued case, all singularities can be described explicitly. In \cite{halburd2025extensionanalyticsolutionsfirstorder}, Halburd, Korhonen, Liu and the author studied the singularity structure of the analytic continuation of solutions to the equation $g(\lambda w)=R(g(w))$, where $0<|\lambda|<1$ and $R$ is a quadratic polynomial. They adapted Mahler's argument to show that the analytic solution \(g\) near zero is branched, and that its analytic continuation yields an infinite-sheeted Riemann surface with an explicit description of the branch points. These works show that we may still describe the singularity structure of a multivalued solution in a complete picture.

In \cite{marshall2002natural,marshall2004natural}, Marshall, van-Brunt, and Wake studied the linear pantograph-type equation
\begin{equation}\label{linearpantoeq:1}
    y''(z)+ay'(z)+by(z)=cy(h(z)),
\end{equation}
near a (super)attracting fixed point $z_0$ of an entire function $h$. This equation is a generalization of 
\begin{equation}\label{linearpantoeq:1qDE}
    ay'(z)+by(z)=cy(qz),
\end{equation}
where $q\neq0,1$; for applications, see \cite{kato1971functional,carr1975functional,iserles1993generalized,derfel1997pantograph}. They showed that the analytic solution $y$ at the fixed point $z_0$ can be analytically continued into a holomorphic solution in the immediate attracting basin $A_{z_0}^0$ of $z_0$, and that the boundary $\partial A_{z_0}^0$ is a natural boundary of $y$; here $A_{z_0}^0$ is the connected component, containing $z_0$, of the set of points whose orbits under $h$ converge to $z_0$. Their proof combines the iteration theory of entire functions with growth estimates of entire functions. 

Motivated by the works of Mahler \cite{mahler1981special} and Marshall et al. \cite{marshall2002natural,marshall2004natural}, we want to generalize the results to nonlinear FDEs with a possibility that the solution could admit a pole at an attracting fixed point. We consider the equation of the form 
\begin{equation}\label{eq:intro:07}
    L[y]=P(y\circ g),
\end{equation}
where $L[y]$ is a differential polynomial in $y$ (Theorem \ref{thm:nev:9}), $P$ is a polynomial, and $g$ is an entire function. The first main result in this paper is to show that in most cases, there are no transcendental meromorphic solution, which allows us to conclude that $y$ is not meromorphic on the complex plane. The key step of the proof uses Nevanlinna theory for functional equations and for compositions of complex functions (see \cite{goldstein1970certain,ishizaki1991conjecture,bergweiler1998meromorphic,rieppo2007class,fletcher2009meromorphic} for some results and applications). In our case $L[y]=P(y\circ g)$: if $g$ is either a transcendental entire function or a polynomial of degree $\mu\geq2$, then $\tau>\sigma\mu$, where $\tau$ and $\sigma$ are the degrees of $L$ and $P$. the proof in the case $\tau=\sigma\mu$ (corresponds to the studied equation (\ref{eq:intro:7}) below) requires some estimates on $A(r,y)=T(r,y)/\ln r$ along the radii $r_{i+1}=d_1r_i^\mu$ (for some constant $d_1>0$).  
After that, we extend the arguments in \cite{marshall2002natural,marshall2004natural} to prove that $y$ can be continued analytically throughout $A_{z_0}^0$, with the exception of some discrete sets of singularities (Theorem \ref{thm:nev:10} and Corollary \ref{cor:nev:2})

There are still two problems to be considered. One is that, by imposing the pole at a fix point, we need to show that such solutions exist. Another is that the description of discrete sets of singularities could be uncertain as we may not in general identify a type of singularity when solving higher order differential equations. Thus, in this paper, we restrict to two first-order nonlinear FDEs. One is 
\begin{equation}
\label{eq:intro:7}
y'+ay^2+by(z^2)=0,
\end{equation}
where $a,b$ are complex constants. Another is an analogue of (\ref{linearpantoeq:1qDE}) given by 
\begin{equation}
\label{eq:intro:8}
y'+ay+by^2(qz)=0,\quad q\neq0.
\end{equation}
Existence of solutions of \eqref{eq:intro:7} and \eqref{eq:intro:8} with a pole at $z=0$ will be shown in Theorem \ref{thm:nev:8} and Corollary \ref{cor:nev:1} by adapting the proof in the classical ODE case. Both equations can be thought as a ``Riccati'' analogues of FDEs and we will see that all the discrete singularities are either poles, algebraic branch points, or logarithmic branch points. This allows us to achieve the results closed to \cite{halburd2025extensionanalyticsolutionsfirstorder} in terms of explicitly describing the singularity structure. Though, the case for \eqref{eq:intro:7} is closer to \cite{halburd2025extensionanalyticsolutionsfirstorder} while that for \eqref{eq:intro:8} is more related to \cite{mahler1981special}, the two functional equations considered in \cite{mahler1981special,halburd2025extensionanalyticsolutionsfirstorder} are actually related where the solutions of these functional equations describe different types of solutions of the same difference equation $\tilde{Y}(z+1)=P(Y(z))$, for some quadratic polynomial $P$. 

The discussion of \eqref{eq:intro:7} is the second main result of this paper. We will use the first main results (Theorem \ref{thm:nev:9} and Corollary \ref{cor:nev:1}) to show that every transcendental solution has the natural boundary $\partial A_0^0=C(0,1)$ in Theorem \ref{thm:fde:1}. We will also see that there are two types of these solutions, one is meromorphic on the unit disk with only a pole at $0$ (Section \ref{subsec:fde:1}), and another is multivalued with infinitely many Riemann sheets (Section \ref{subsec:fde:2}). What is even interesting is that to show in the second case that only multivalued solutions exist, we need to eliminate the possibility where $y$ is meromorphic with infinitely many poles in the unit disk. To prove the last statement, we will use the rescaling lemma \cite{Zalcman1975heuristic} (see also \cite[Ch.4, §4.2]{Steinmetz2017nevanlinnanormal}) to estimate the number of poles of $y$, as a solution of a Riccati differential equation (similar to the approximation of Painlev\'e I solutions by elliptic functions \cite{steinmetz2002value}). Once this pole counting is controlled, we will use Nevanlinna theory on the unit disk, where we estimate the characteristic function of a function associated with $y$ by averaging over rays, which has appeared in many works such as \cite{Heittokangas2000complex,HeittokangasKorhonenRattya2009growth,Grohn2018slowly}. 

The last part of the paper focus on the equation \eqref{eq:intro:8}. In this case, the nature of singularities of the solutions depends on $q$ (Theorem \ref{thm:qde:2}).
When $|q|<1$, the solutions are meromorphic. When $|q|=1$ and $q$ is not a root of unity, they have a natural boundary. When $|q|>1$, the continuation must have branch points, whose structure can be described as in \cite[§4]{halburd2025extensionanalyticsolutionsfirstorder} (Section \ref{subsec:qde:1}). When $q$ is a root of unity, (\ref{eq:intro:8}) reduces to a system of ODEs which in general is not integrable\footnote{In the sense of not having enough first integrals}. In this case, we will characterize all its meromorphic solutions using arguments (constructing small functions) similar to those in \cite{halburd2015all,meng2024meromorphicsolutions3dlotkavolterra}.

The paper is organized as follows. In Section~\ref{sec:nev}, we present Nevanlinna theory (Section \ref{subsec:nev:1}), prove the existence of solutions with a pole at $z=0$ (Section \ref{subsec:nev:2}), and show that solutions of (\ref{eq:intro:7}) and (\ref{eq:intro:8}) cannot, in general, be meromorphic (Section \ref{subsec:nev:3}). Sections~\ref{sec:fde} and~\ref{sec:qde} use the results of Section~\ref{sec:nev} to describe the singularity structure of the solutions of (\ref{eq:intro:7}) and (\ref{eq:intro:8}). Section~\ref{sec:disc} discusses some open problems. Appendix~\ref{sec:appB} contains the composition estimates used in Section~\ref{sec:nev}.

\medskip
\noindent\textbf{Notation.} Throughout, $\mathbb{N}=\{1,2,3,\dots\}$, $D(a,r)=\{z:|z-a|<r\}$ and $C(a,r)=\{z:|z-a|=r\}$. For an attracting fixed point $z_0$, $A^0_{z_0}$ denotes its immediate basin of attraction and $\partial A^0_{z_0}$ denotes its boundary.

\section{Main lemmas for FDEs}
\label{sec:nev}

We will prove that certain FDEs in (\ref{eq:intro:07}) do not admit any nonconstant meromorphic solutions.
\subsection{Classical Nevanlinna theory}
\label{subsec:nev:1}

In the next two sections we study the singularity structure of the analytic continuation of the solutions of (\ref{eq:intro:7}) and (\ref{eq:intro:8}). In the generic case, we show that these solutions cannot be meromorphic, which allows us to prove the existence of natural boundaries or branch points. For this we use basic results of classical Nevanlinna theory. We recall the definitions and some important theorems without proof; see \cite{hayman1964meromorphic,laine93,golʹdberg2008value}.

\begin{definition}
\label{def:nev:1}
    Let $f$ be a meromorphic function, and let $n(r,f)$ be the number of poles of $f$ counted with multiplicities inside $\{t\in\mathbb{C}:|t|\leq r\}$. We define
    \begin{align*}
    &\mbox{Nevanlinna counting function:} & &N(r,f)=\int_0^r\frac{n(s,f)-n(0,f)}{s}\mathrm{d} s+n(0,f)\ln r,\\
    &\mbox{Proximity function:} & &m(r,f)=\frac{1}{2\pi}\int_0^{2\pi}\ln^+|f(r\e^{i\theta})|\mathrm{d}\theta.
    \end{align*}
    We define the Nevanlinna characteristic by
    \[
    T(r,f)=m(r,f)+N(r,f).
    \]
We denote $U(r,a,f):=U(r,1/(f-a))$ for $a\in\mathbb{C}$, where $U$ can be either $m,~N$ or $T$ above; $U(r,f)$ is sometimes written as $U(r,\infty,f)$.
\end{definition}

\begin{theorem}[Nevanlinna's First Main Theorem]
\label{thm:nev:1}
    Let $a\in\mathbb{C}$, then
    \[T(r,f)=T(r,a,f)+O(1)\quad
    \mbox{\ as\ \  }r\to\infty.
    \]
\end{theorem}

\begin{theorem}
\label{thm:nev:2}
Let $U$ be $N$, $m$ or $T$ in Definition \ref{def:nev:1}, and let $f,g$ be meromorphic.  Then $U(r,fg)\leq U(r,f)+U(r,g)+O(1),~ U(r,f+g)\leq U(r,f)+U(r,g)+O(1)$.
\end{theorem}

\begin{definition}
\label{def:nev:2}
For functions $P_1(r),P_2(r)$, if there exist $\omega_1,\omega_2>0$ such that $\omega_1 P_1\leq P_2\leq\omega_2 P_1$ for all large $r$, we write $P_1\asymp P_2$.

Most results in Nevanlinna theory hold outside a set of finite Lebesgue measure. We also use the notation $P_1\asymp P_2$ when the inequalities hold only outside such a set.
\end{definition}

\begin{theorem}
\label{thm:nev:3}
    Let $f$ be meromorphic. Then
    \begin{itemize}
        \item $f$ is a constant if and only if $T(r,f)=O(1)$,
        \item $f$ is a non-constant rational function if and only if $T(r,f)\asymp \ln r$,
        \item $f$ is a transcendental function if and only if $\ln r=o(T(r,f))$.
    \end{itemize}
\end{theorem}

\begin{theorem}
\label{thm:nev:4}
    A meromorphic function $f$ is transcendental if and only if $A(r,f):=T(r,f)/\ln r\to\infty$ as $r\to\infty$. In this case, $A(r,f)$ is increasing for all large $r$.
\end{theorem}

\begin{definition}
\label{def:nev:3}
Let $G(r)$ be a non-negative function such that $G(r)=o(T(r,f))$ as $r\to\infty$ outside a set of finite Lebesgue measure\footnote{also known as linear measure}. We denote $G(r)=S(r,f)$. Any such function $G$ is called a small function with respect to $f$ in the Nevanlinna sense.  We also call a meromorphic function $g$ small with respect to $f$ if $T(r,g)$ is small with respect to $f$.
\end{definition}

The following theorem is a strong form of the Lemma on the Logarithmic Derivative (LOTLD) \cite[Ch.2]{golʹdberg2008value}.
\begin{theorem}
\label{thm:nev:5}
Given $0<\alpha<1$ and a meromorphic function $f$, then
\begin{equation}
\label{eq:nev:1}
m\left(r,\frac{f'}{f}\right)\leq\frac{\ln^+T(R,f)}{\alpha}+\max\left\{2,\frac{1}{\alpha}\right\}\left(\ln^+\frac{1}{R-r}+\ln R\right)+O(\ln R).
\end{equation}
for all $1<r<R<\infty$. Moreover,
\[
\sup\left\{m\left(r,\frac{f^{(n)}}{f^{(n-1)}}\right),m\left(r,\frac{f^{(n)}}{f}\right)\right\}\leq O\left(\sum_{j=1}^{n}\ln^{\circ j+}T(R_{j},f)+\ln R_n\right)
\]
for all large $r<R_1<\cdots<R_n$, where $\ln^{\circ j+}=\ln^+\circ\cdots\circ\ln^+~(j\text{-times})$.
\end{theorem}

The LOTLD is usually stated as follows.
\begin{theorem}[LOTLD]
\label{thm:nev:6}
Let $f$ be a non-constant meromorphic function. Then
\[
m(r,f'/f)=S(r,f).
\]
Moreover, $m(r,f^{(k)}/f)=S(r,f)$ for all $k\in\mathbb{N}$. Hence, $T(r,f^{(n)})=O(T(r,f))$.
\end{theorem}

\begin{theorem}[Valiron--Mohon'ko]
\label{thm:nev:7}
Let $R(f)=P(f)/Q(f)$ where $P(f)=a_0+a_1f+\cdots+a_pf^p$ and $Q(f)=b_0+b_1f+\cdots+b_qf^q$ such that $\gcd(P,Q)=1$. If $T(r,a_i)=S(r,f)$ and $T(r,b_j)=S(r,f)$ for $i=0,\dots,p$ and $j=0,\dots,q$, then $T(r,R(f))=\max\{p,q\}T(r,f)+S(r,f)$.
\end{theorem}

\subsection{Existence of Laurent series}
\label{subsec:nev:2}

In Sections \ref{sec:fde} and \ref{sec:qde} we discuss solutions with a simple pole at $z=0$ of the FDEs (\ref{eq:intro:7}) and (\ref{eq:intro:8}). In other words, we look for solutions of the form
\begin{equation}
    \label{eq:nev:2}
y=\frac{\theta_{-1}}{z}+\sum_{j=0}^\infty \theta_jz^j,
\end{equation}
where the $\theta_j$ are constants. We need to show that the analytic part $\sum_{j=0}^\infty \theta_jz^j$ of the formal series converges. The proof is standard and elementary: we construct a majorizing series $\hat{y}$, analytic about $z=0$, whose coefficients $\hat{\theta}_j$ bound the coefficients $\theta_j$ (see \cite[Ch.2]{wasow2018asymptotic} and \cite[§2.4]{hille1997ordinary}).

\begin{theorem}
\label{thm:nev:8}
Let $y$, given by (\ref{eq:nev:2}), be a formal Laurent series solution of either
\begin{equation}
\label{eq:nev:3}
y'(z)+a(z)y^2(z)+b(z)y(z)+d(z)y(z^2h(z))+f(z)=0,
\end{equation}
or
\begin{equation}
\label{eq:nev:4}
{\begin{aligned}
&y'(z)+a(z)y^2(z)+b(z)y(z)+c(z)y(z\check{h}(z))\\&+d(z)y^2(z\check{h}(z))+e(z)y(z)y(z\check{h}(z))+f(z)=0.
\end{aligned}}
\end{equation}
Here $a,b,c,d,e,f,h$ and $\check{h}$ are analytic at $0$, with $h(0)\neq0$, $\check{h}(0)\neq0$ and $|\check{h}(0)|<1$; when $\check{h}(z)\equiv q$ is constant, so that $y(z\check{h}(z))=y(qz)$, we allow $|q|\leq1$. We write $a(z)=\sum_{j=0}^\infty a_jz^j$ for the Taylor series of $a$, and similarly for $b,c,d,e,f,h$ and $\check{h}$.
If $a_0,d_0,e_0$ are such that $\theta_{-1}\neq0$ and $\Srec(n)\neq0$ for all $n\geq-1$, then the analytic part of (\ref{eq:nev:2}) converges in a small disk around $z=0$.
\end{theorem}

Here, $\theta_{-1}=(h_0-d_0)/(a_0h_0)$ in (\ref{eq:nev:2}) for equation (\ref{eq:nev:3}) and $\theta_{-1}=\check{h}_0^2/(a_0\Check{h}_0^2+e_0\Check{h}_0+d_0)$ in (\ref{eq:nev:2}) for (\ref{eq:nev:4}). Hence, we need the additional assumptions $a_0(h_0-d_0)\neq0$ for (\ref{eq:nev:3}) and $a_0\Check{h}_0^2+e_0\Check{h}_0+d_0\neq0$ for (\ref{eq:nev:4}). In fact, if $h_0=d_0$, (\ref{eq:nev:2}) still exists and $a_0$ is zero\footnote{This is the resonance condition, where $\theta_{-1}$ is arbitrary.}.
Now we assume that $\theta_{-1}\neq0$. To show the existence, we observe the recurrence relation:
\begin{equation}
\label{eq:nev:5}
\Srec(n)\theta_{n+1}=\Trec(\theta_{-1},\theta_0,\theta_1,\dots,\theta_{n})
\end{equation}
where $\Srec$ and $\Trec$ are polynomials and $\Srec(n)$ depends only on $a_0,~d_0,~e_0$. The zeros of $\Srec(n)$ are the resonances. When $\Srec(n)\neq0$, the coefficients $\theta_0,\theta_1,\dots$ are determined uniquely by the recurrence relation (\ref{eq:nev:5}). When $\Srec(n)=0$, we obtain the resonance condition $\Trec(\theta_{-1},\theta_0,\theta_1,\dots,\theta_{n})=0$. The following corollary treats the case $\Srec(n)=0$.

\begin{cor}
\label{cor:nev:1}
If the condition $\Srec(n)\neq0$ in Theorem \ref{thm:nev:8} is relaxed, then there are at most finitely many $n$ such that $\Srec(n)=0$. In this case, the conclusion of Theorem \ref{thm:nev:8} remains true, subject to the resonance conditions.
\end{cor}

\begin{remark}
    The existence of an analytic solution at $z=0$ of (\ref{eq:nev:3}) and (\ref{eq:nev:4}) is an immediate consequence of Oberg's result \cite[Th.2.1]{oberg1971local} on FDEs near an attracting fixed point; the authors of \cite{marshall2002natural,marshall2004natural} use this result to prove the existence of an analytic solution at $z=0$ of a pantograph equation.
\end{remark}

\begin{proof}[Proof of Theorem \ref{thm:nev:8}]
We begin with (\ref{eq:nev:3}), and first assume that $h\equiv1$. Then the recurrence relation (\ref{eq:nev:5}) becomes
\begin{equation}
\label{eq:appA:1}
(n+1-2\theta_{-1}a_0)\theta_{n+1}=P_n(\theta_{-1},\theta_0,\dots,\theta_{n}),
\end{equation}
where $P_{-1}=(a_1\theta_{-1}+b_0+d_1\theta_{-1})\theta_{-1}$ and the $P_n$ are polynomials, whose explicit form we do not need. Since $n+1-2\theta_{-1}a_0\neq0$ for all $n$, there exists $K>0$ such that $|n+1-2\theta_{-1}a_0|^{-1}\leq K$ for $n\geq0$. Let $\hat{y}=\sum_{j=0}^\infty\hat{\theta}_jz^j$ be defined by $\hat{\theta}_0=|\theta_0|$ and
\begin{equation}
\label{eq:appA:2}
\hat{y}=Kz(\hat{a}\hat{y}^2+\hat{b}\hat{y}+\hat{d}\hat{y}+\hat{f})+\hat{\theta}_0,
\end{equation}
where
\begin{align*}
&\hat{a}=\sum_{j=0}^\infty|a_j|z^j,\qquad \hat{b}=\sum_{j=0}^\infty\big(|b_j|+|2\theta_{-1}a_{j+1}|\big)z^j,\qquad \hat{d}=\Big(\sum_{j=0}^\infty|d_j|z^j\Big)\Big(\sum_{j=0}^\infty z^j\Big),\\
&\hat{f}=\sum_{j=0}^\infty\big(|f_j|+|\theta_{-1}^2a_{j+2}|+|\theta_{-1}b_{j+1}|+|\theta_{-1}d_{j+2}|\big)z^j.
\end{align*}
These majorants are chosen so that the recurrence relation for $\hat{y}$ gives $|\theta_j|\leq\hat{\theta}_j$ for all $j$. For instance, the contribution of the term $d(z)y(z^2)$ to $P_n$ in (\ref{eq:nev:5}) is dominated by the contribution of $\hat{d}\hat{y}$. The same principle applies to a general $h$ and to (\ref{eq:nev:4}); in those cases we only give the analogous choices in (\ref{eq:appA:2}), without further explanation. The existence of $\hat{y}$ follows from \cite[p.300]{ahlfors1979complex}.

For a general $h$, analytic and non-zero at $z=0$, we set\footnote{The series $\sum_{j=0}^\infty(z\hat{h})^j$ converges for all $z$ in a small enough disk around $0$.}
\begin{align*}
&\hat{d}=\Big(\sum_{j=0}^\infty|d_j|z^j\Big)\Big(\sum_{j=0}^\infty(z\hat{h})^j\Big),\qquad \hat{h}=\sum_{j=0}^\infty|h_j|z^j,\\
&\hat{f}=\sum_{j=0}^\infty\big(|f_j|+|\theta_{-1}^2a_{j+2}|+|\theta_{-1}b_{j+1}|+|\theta_{-1}d_{j+2}|+|m_j|\big)z^j,
\end{align*}
where $\sum_{j=0}^\infty m_jz^j$ is the analytic part of $d(z)\theta_{-1}/(z^2h(z))$. A similar argument shows that $\hat{y}$ exists.

We now turn to (\ref{eq:nev:4}). First, assume that $\check{h}(z)\equiv q$ with $|q|\leq1$. Then (\ref{eq:nev:5}) can be written as $\Srec(n)\theta_{n+1}=P_n(\theta_{-1},\dots,\theta_{n})$, where
\begin{align*}
&\Srec(n)=n+1-2\theta_{-1}a_0-2\theta_{-1}d_0q^n-\theta_{-1}e_0q^{n+1}-\theta_{-1}e_0/q,\\
&P_{-1}=(a_1\theta_{-1}+b_0+c_0/q+d_1\theta_{-1}/q+e_1\theta_{-1}/q)\theta_{-1},
\end{align*}
and the $P_n$ are polynomials.\footnote{For a general $\check{h}$, the explicit form of $P_n$ is too lengthy to be useful, and we omit it.} Since $\Srec(n)\neq0$, there exists $K>0$ such that $|\Srec(n)|^{-1}\leq K$ for $n\geq0$. Let $\hat{y}=\sum_{j=0}^\infty\hat{\theta}_jz^j$ satisfy
\begin{equation}
\label{eq:appA:3}
\hat{y}=Kz(\hat{a}\hat{y}^2+\hat{b}\hat{y}+\hat{c}\hat{y}+\hat{d}\hat{y}^2+\hat{e}\hat{y}^2+\hat{f})+\hat{\theta}_0,
\end{equation}
where
\begin{align*}
&\hat{a}=\sum_{j=0}^\infty|a_j|z^j,\qquad \hat{b}=\sum_{j=0}^\infty\big(|b_j|+|2\theta_{-1}a_{j+1}|+|\theta_{-1}e_{j+1}|\big)z^j,\\
&\hat{c}=\sum_{j=0}^\infty\big(|c_j|+|2\theta_{-1}d_{j+1}/q|+|\theta_{-1}e_{j+1}/q|\big)z^j,\\
&\hat{d}=\sum_{j=0}^\infty|d_j|z^j,\qquad\hat{e}=\sum_{j=0}^\infty|e_j|z^j,\\
&\hat{f}=\sum_{j=0}^\infty\big(|f_j|+|\theta_{-1}^2a_{j+2}|+|\theta_{-1}b_{j+1}|+|\theta_{-1}c_{j+1}/q|\\
&\hspace{4.5em}+|\theta_{-1}^2d_{j+2}/q^2|+|\theta_{-1}^2e_{j+2}/q|\big)z^j.
\end{align*}
If $\hat{y}$ exists, then again $|\theta_j|\leq\hat{\theta}_j$ for $j\geq0$. Writing $\hat{y}=Y/z$, (\ref{eq:appA:3}) becomes
\begin{equation}
\label{eq:appA:4}
K(\hat{a}+\hat{d}+\hat{e})Y^2-Y+z\big(K(\hat{b}Y+\hat{c}Y+\hat{f})+\hat{\theta}_0\big)=0,
\end{equation}
and $Y$ is analytic at $0$ by \cite[p.300]{ahlfors1979complex}. Hence $\hat{y}$ exists.

For a general $\check{h}$, we modify the argument as follows. The recurrence relation (\ref{eq:nev:5}) takes the form
\[
\big(n+1-2\theta_{-1}a_0-2\theta_{-1}d_0\check{h}_0^n-\theta_{-1}e_0\check{h}_0^{n+1}-\theta_{-1}e_0/\check{h}_0\big)\theta_{n+1}=P_n(\theta_{-1},\theta_0,\dots,\theta_{n}).
\]
Let $\sum_{j=0}^\infty\tilde{e}_jz^j$ be the analytic part of $e_0\theta_{-1}\big(1/(z\check{h}(z))-1/(z\check{h}_0)\big)$, let $\sum_{j=0}^\infty\tilde{f}_jz^j=\theta_{-1}^2\sum_{j=0}^\infty e_{j+2}z^j/\check{h}(z)$, and let $\sum_{j=0}^\infty\check{f}_jz^j$ be the analytic part of
\[
\frac{e_0\theta_{-1}^2}{z^2\check{h}(z)}+\frac{e_1\theta_{-1}^2}{z\check{h}(z)}+\frac{c_0\theta_{-1}}{z\check{h}(z)}+\sum_{j=0}^\infty \frac{c_{j+1}\theta_{-1}z^j}{\check{h}(z)}.
\]
We set $\hat{\check{h}}=\sum_{j=0}^\infty|\check{h}_j|z^j$\footnote{Since $\check{h}$ is analytic at $0$ with $|\check{h}(0)|<1$, we have $\hat{\check{h}}(z)\leq\epsilon<1$ for all small enough $|z|$, so $\sum_{j=0}^\infty\hat{\check{h}}^j$ converges.} and
\begin{align*}
&\hat{b}=\sum_{j=0}^\infty\big(|b_j|+|2\theta_{-1}a_{j+1}|+|\tilde{e}_j|\big)z^j,\qquad \hat{c}=\Big(\sum_{j=0}^\infty|c_j|z^j\Big)\sum_{j=0}^\infty\hat{\check{h}}^j,\\
&\hat{d}=\Big|\frac{2d_0\theta_{-1}}{\check{h}_0}\Big|\Big(\sum_{j=0}^\infty|\check{h}_{j+1}|z^j\Big)\Big(\sum_{j=0}^\infty\hat{\check{h}}^j\Big)+\sum_{j=0}^\infty|\tilde{d}_j|z^j,
\end{align*}
where $\sum_{j=0}^\infty\tilde{d}_jz^j$ is the analytic part of $2d_0\theta_{-1}\big(1/(z\check{h}(z))-1/(z\check{h}_0)\big)$. Further, let
\begin{align*}
&\hat{e}_1=\Big(\sum_{j=0}^\infty|\theta_{-1}e_{j+1}|z^j\Big)\sum_{j=0}^\infty\hat{\check{h}}^j,\qquad \hat{e}_3=\Big(\sum_{j=0}^\infty|e_j|z^j\Big)\sum_{j=0}^\infty\hat{\check{h}}^j,\\
&\hat{e}_2=\sum_{j=0}^\infty|\check{e}_j|z^j,\quad\text{where }\sum_{j=0}^\infty\check{e}_jz^j=\sum_{j=0}^\infty \frac{e_{j+1}\theta_{-1}z^j}{\check{h}(z)},\\
&\hat{f}=\sum_{j=0}^\infty\big(|f_j|+|\theta_{-1}b_{j+1}|+|a_{j+2}\theta_{-1}^2|+|\tilde{f}_j|+|\check{f}_j|\big)z^j,
\end{align*}
and let $\hat{y}$ satisfy
\begin{equation}
\label{eq:appA:5}
\hat{y}=Kz\big(\hat{a}\hat{y}^2+\hat{b}\hat{y}+\hat{c}\hat{y}+\hat{d}\hat{y}^2+(\hat{e}_1+\hat{e}_2)\hat{y}+\hat{e}_3\hat{y}^2+\hat{f}\big)+\hat{\theta}_0.
\end{equation}
As before, $\hat{y}$ exists and $|\theta_j|\leq\hat{\theta}_j$ for all $j$.
\end{proof}

\begin{proof}[Proof of Corollary \ref{cor:nev:1}]
For (\ref{eq:nev:3}), $\Srec(n)=0$ for at most one $n$. For (\ref{eq:nev:4}), the set $\{n\in\mathbb{N}:\Srec(n)=0\}$ is finite, since $|\Srec(n)|\to\infty$ as $n\to\infty$; let $N$ be its largest element. To show that the analytic part of the Laurent series solution of (\ref{eq:nev:4}) converges, we only need to modify (\ref{eq:appA:5}) as follows; the proof for (\ref{eq:nev:3}) is similar. We again take $\hat{y}=\sum_{j=0}^\infty\hat{\theta}_jz^j$, now with $\hat{\theta}_j=|\theta_j|$ for $j=0,\dots,N$, and add terms to the right-hand side of (\ref{eq:appA:5}):
\begin{equation}
\label{eq:appA:6}
\hat{y}=Kz\big(\hat{a}\hat{y}^2+\hat{b}\hat{y}+\hat{c}\hat{y}+\hat{d}\hat{y}^2+(\hat{e}_1+\hat{e}_2)\hat{y}+\hat{e}_3\hat{y}^2+\hat{f}\big)+\hat{\theta}_0+\sum_{j=1}^N(\hat{\theta}_j-K_j)z^j,
\end{equation}
where $K_j$ is the coefficient of $z^j$ in the right-hand side of (\ref{eq:appA:5}). Then (\ref{eq:appA:6}) shows that $\hat{y}=\hat{\theta}_0+\hat{\theta}_1z+\cdots+\hat{\theta}_Nz^N+O(z^{N+1})$, with $\hat{\theta}_j=|\theta_j|$ for $j\leq N$ and $\hat{\theta}_j\geq|\theta_j|$ for $j>N$. The resonance condition at each positive integer root of $\Srec(n)$ need not hold automatically (see Theorem \ref{thm:qde:2}); it may impose conditions on $a,\dots,f$. In that case, the series exists only when these conditions hold.
\end{proof}

\subsection{Non-meromorphic analytic continuation}
\label{subsec:nev:3}

Now we prove the first main result in this paper.

\begin{theorem}
\label{thm:nev:9}
Let $y$ be a transcendental meromorphic function. Let $L$ be the operator defined by
\[
L[y]=\sum_{j=0}^qa_jy^j(y')^{j_1}\cdots(y^{n_j})^{j_{n_j}},
\]
where the $a_j$ are meromorphic functions such that $T(r,a_j)=o(T^*(r,y))$. Here, $T^*(r,y)=T(r,y)/(\ln\ln r)^{1+\epsilon}$ for some $\epsilon>0$. We may rewrite $L$ as $L[y]=\sum_{i=0}^\tau y^iP_i(y'/y,\dots,y^{(n_i)}/y)$, where $P_i$ is a polynomial in $y'/y,\dots,y^{(n_i)}/y$ whose coefficients $a_{il}$ satisfy $T(r,a_{il})=o(T^*(r,y))$. Let $g$ be an entire function that is neither of the form $az+b$ with $b\neq0$ nor of the form $\gamma z$ with $|\gamma|\leq1$. If $y$ satisfies an equation
\[
L[y]=P(y\circ g (z)),
\]
where $P(t)=\sum_{i=0}^\sigma c_it^i$ with $T(r,c_i)=o(T^*(r,y))$ and $c_\sigma=1$, then $g$ must be a polynomial. Furthermore, if $N(r,L[y])\leq \tau N(r,y)+o(T^*(r,y))$, then the following hold:
\begin{enumerate}
    \item when $g(z)=\gamma z,~|\gamma|>1$, then $\tau\geq\sigma$.
    \item when $\deg g=\mu\geq 2$, then $\tau>\sigma\mu$.
\end{enumerate}
If the conditions $o(T^*(r,y))$ are replaced by $o(T(r,y))$, then the above statements remain true, except that (2) must be replaced by:
    \begin{enumerate}
        \item[(2$'$)] when $\deg g=\mu\geq 2$, then either $\tau>\sigma\mu$, or $\tau=\sigma\mu$ and $y$ has order $\rho=\limsup_{r\to\infty}\ln T(r,y)/\ln r=0$.
    \end{enumerate}
\end{theorem}
The condition $c_\sigma=1$ only guarantees that $c_\sigma\not\equiv0$. If $c_\sigma$ is a meromorphic function satisfying the same growth condition as the other coefficients, we can divide both sides of $L[y]=P(y\circ g(z))$ by $c_\sigma$.

\begin{proof}
First, we show that $g$ is not transcendental. Assume the contrary. By Theorem \ref{thm:nev:5},
\begin{equation}
\label{eq:nev:6}
T(r,L[y])\leq O( T(r,y))+O\left(\sum_{j=1}^v\ln^{\circ j+}T(R_j,y)+\ln R_v\right)\leq O(T(R_v,y)),
\end{equation}
where we choose $R_v=r+\frac{1}{4T(r,y\circ g)}$. On the other hand, $T(r,L[y])=T(r,P(y\circ g))=\sigma T(r,y\circ g)+o(T(r,y))$ by Theorem \ref{thm:nev:7}. Together with (\ref{eq:nev:6}), this gives
\[
T(r,y\circ g)\leq O\left(T\left(r+\frac{1}{T(r,y\circ g)},y\right)\right),
\]
which contradicts (\ref{eq:appB:8}) in Appendix \ref{sec:appB}. Hence $g$ is a polynomial.

Let $g=b_\mu z^\mu+\cdots+b_0$ with $\mu\geq2$ and $b_\mu\neq0$. Taking the characteristic function of both sides of $P(y\circ g)=L[y]$, and using $N(r,L[y])\leq \tau N(r,y)+o(T(r,y))$ and Theorem \ref{thm:nev:5}, we obtain
\begin{equation}
\label{eq:nev:7}
    \sigma T(r,y\circ g)\leq \tau T(r,y)+O(\ln^+T(R_v,y))+O(\ln R_v)+o(T(r,y))
\end{equation}
for any $R_v>r$. By the left-hand inequality in (\ref{eq:appB:4}), $T(r,y\circ g)\geq T(d_1r^\mu,y)-K_1$. We choose $R_v=d_1r^\mu$; since $\ln^+T(R,y)=o(T(R,y))$ and $\ln r=o(T(r,y))$, (\ref{eq:nev:7}) gives
\begin{equation}
\label{eq:nev:8}
    (\sigma-o(1))\,T(d_1r^\mu,y)\leq \tau T(r,y)+o(T(r,y)).
\end{equation}
On the other hand, $A(r,y)=T(r,y)/\ln r$ is increasing for all large $r$ by Theorem \ref{thm:nev:4}, so
\begin{equation}
\label{eq:nev:9}
T(d_1r^\mu,y)\geq\frac{\mu\ln r+\ln d_1}{\ln r}\,T(r,y)=(\mu+o(1))\,T(r,y).
\end{equation}
If $\tau\leq\sigma\mu-1$, then (\ref{eq:nev:8}) and (\ref{eq:nev:9}) give $(\sigma\mu-o(1))T(r,y)\leq(\sigma\mu-1+o(1))T(r,y)$, a contradiction. Hence $\tau\geq\sigma\mu$.

Suppose now that $\tau=\sigma\mu$. Then, by (\ref{eq:nev:8}), for every $\delta>0$ we have
\begin{equation}
\label{eq:nev:10}
    T(d_1r^\mu,y)\leq \mu(1+\delta)\,T(r,y)\qquad\text{for all }r\geq R_0,
\end{equation}
for some $R_0=R_0(\delta)$. Let $\rho=\limsup_{r\to\infty}\ln T(r,y)/\ln r$ be the order of $y$. Taking logarithms in (\ref{eq:nev:10}), we obtain
\[
\frac{\ln T(d_1r^{\mu},y)}{\ln(d_1r^\mu)}\leq\frac{\ln T(r,y)+O(1)}{\mu \ln r+\ln d_1},
\]
which yields $\rho\leq\rho/\mu$. Thus $\rho=0$ or $\rho=+\infty$.

We show that $\rho=+\infty$ is impossible. The argument does not depend on $d_1$, so for convenience we take $d_1=1$; in general, $r^\mu$ is replaced by $d_1r^\mu$ throughout. Fix $r_0\geq R_0$ such that $r_0^{\mu-1}\geq2\mu(1+\delta)$. By (\ref{eq:nev:10}), for every $r\geq r_0$,
\[
\frac{T(r^\mu,y)}{r^\mu}\leq\frac{\mu(1+\delta)}{r^{\mu-1}}\cdot\frac{T(r,y)}{r}\leq\frac12\cdot\frac{T(r,y)}{r}.
\]
Hence, by induction, for every $s\in[r_0,r_0^\mu]$ and every $n\geq0$,
\begin{equation}
\label{eq:nev:11}
\frac{T(s^{\mu^n},y)}{s^{\mu^n}}\leq2^{-n}\,\frac{T(s,y)}{s}\leq2^{-n}\,\frac{T(r_0^\mu,y)}{r_0}.
\end{equation}
Now suppose that $\rho=+\infty$. Then for every $N>0$ there exist arbitrarily large $r$ with $T(r,y)/r\geq N$. Every $r\geq r_0$ can be written as $r=r_0^{\mu^{p}}$ with $p\geq0$, and then $r=s^{\mu^n}$ with $n=\lfloor p\rfloor$ and $s=r_0^{\mu^{p-\lfloor p\rfloor}}\in[r_0,r_0^\mu)$. By (\ref{eq:nev:11}),
\[
N\leq\frac{T(r,y)}{r}\leq2^{-\lfloor p\rfloor}\,\frac{T(r_0^\mu,y)}{r_0},
\]
and the right-hand side tends to $0$ as $r\to\infty$, a contradiction. Hence $\rho\neq+\infty$, so $\rho=0$. Thus either $\tau>\sigma\mu$, or $\tau=\sigma\mu$ and $\rho=0$; this proves (2$'$).

Now we prove the case $\tau=\sigma\mu$ and $\rho=0$.
Here we use the stronger condition $o(T^*(r,y))$ on the coefficients. Recall the following strong form of the LOTLD, without an exceptional set \cite[Exercise 1, p.91]{golʹdberg2008value}: if $f$ is a meromorphic function of order less than $1$, then $m(r,f^{(n)}/f)=o(1)$ as $r\to\infty$. Since $\rho=0$, we have
\begin{equation}
\label{eq:nev:12}
    m\left(r,\frac{y^{(n)}}{y}\right)=o(1).
\end{equation}
By (\ref{eq:nev:12}), Theorem \ref{thm:nev:7} and the hypotheses on the coefficients,
\begin{align*}
\sigma T(r,y\circ g)&=T(r,P(y\circ g))+o(T^*(r,y))\\
&=T(r,L[y])+o(T^*(r,y))\\
&\leq \tau T(r,y)+o(T^*(r,y)).
\end{align*}
Since $\tau=\sigma\mu$, the left-hand inequality in (\ref{eq:appB:4}) gives
\begin{equation}
\label{eq:nev:13}
    T(d_1r^{\mu},y)\leq \mu T(r,y)+o(T^*(r,y)).
\end{equation}
Dividing by $\ln(d_1r^\mu)=\mu\ln r+\ln d_1$, we obtain, for all large $r$,
\begin{equation}
\label{eq:nev:14}
    A(d_1r^{\mu},y)\leq A(r,y)\left(1+\frac{-\ln d_1}{\mu\ln r+\ln d_1}\right)\left(1+\frac{1}{(\ln\ln r)^{1+\epsilon}}\right).
\end{equation}
Let $r_0$ be large with $d_1r_0^{\mu-1}>1$, and let $r_{i+1}=d_1r_i^{\mu}$ for $i\geq0$. Then $r_i$ increases to $\infty$, and $\ln r_i+\beta=\mu^i(\ln r_0+\beta)$ with $\beta=\ln d_1/(\mu-1)$, so $\ln r_i$ grows geometrically and $\ln\ln r_i=i\ln\mu+O(1)$. Applying (\ref{eq:nev:14}) with $r=r_0,\dots,r_{k-1}$, we obtain
\begin{equation}
\label{eq:nev:15}
    A(r_k,y)\leq A(r_0,y)\prod_{i=0}^{k-1}\left(1+\frac{-\ln d_1}{\mu\ln r_i+\ln d_1}\right)\left(1+\frac{1}{(\ln\ln r_i)^{1+\epsilon}}\right).
\end{equation}
The series
\[
\sum_{i=0}^{\infty}\frac{|\ln d_1|}{\mu\ln r_i+\ln d_1}\quad\text{and}\quad\sum_{i=0}^\infty\frac{1}{(\ln\ln r_i)^{1+\epsilon}}
\]
both converge, so the infinite product converges, and $A(r_k,y)=O(A(r_0,y))$ for all $k$. Since $r_k\to\infty$, this contradicts $A(r,y)\to\infty$ (Theorem \ref{thm:nev:4}). Hence $\tau>\sigma\mu$, which proves (2).

Finally, we discuss the case $g(z)=\gamma z$ with $|\gamma|>1$. Suppose that $\tau+1\leq \sigma$. Arguing as above, we obtain
\begin{align*}
&T(r,P(y\circ g))=\sigma T(r,y(\gamma z))+o(T(r,y))\geq (\tau+1)T(r|\gamma|,y)+o(T(r,y)),\\
&T(r,L[y])\leq \tau T(r,y)+O(\ln^+T(R_v,y))+o(T(r,y)).
\end{align*}
Choosing $R_v=|\gamma|r$ gives $(\tau+1-o(1))T(r|\gamma|,y)\leq \tau T(r,y)$, a contradiction. Hence $\tau\geq\sigma$, which proves (1).
\end{proof}

\begin{remark}
\label{rem:nev:2}
The above remains valid if $T^*(r,y)=u(r)$, where $u$ is a positive continuous function such that $\sum_{i=0}^\infty u(r_i)/T(r_i,y)<\infty$, where $r_{i+1}=d_1r_i^\mu$ for some large $r_0$.
\end{remark}


Now we generalize the results in \cite{marshall2002natural,marshall2005holomorphic} to some nonlinear FDEs. Theorem \ref{thm:nev:10} and Corollary \ref{cor:nev:2} are nonlinear analogues of the results in \cite[Lemmas 4.25 and 4.34, Corollaries 4.26 and 3.35, and Theorem 4.31]{marshall2005holomorphic}.
We first introduce some definitions and facts.

\begin{definition}
\label{def:nev:4}
Let $g$ be an entire function or a rational function. A sequence of functions $\{g^{\circ n}\}$ is said to be normal at $w_0$ if there exists a neighborhood $D$ of $w_0$ such that every subsequence of $\{g^{\circ n}(z)\}$ has a further subsequence converging uniformly in $D$; here, convergence to $\infty$ with respect to the spherical distance is also allowed. However, we can map this point to a finite point, and the spherical distance can then be replaced locally by the usual complex modulus.

The Julia set of $g$ is the set $J(g)$ of all points $w\in\mathbb{C}$ such that the sequence $(g^{\circ n})$ is not normal in any neighborhood of $w$. When $g$ is a rational function, the Julia set may also contain the point at infinity.
\end{definition}

We state some facts about the Julia set $J(g)$ without proof; see \cite[Ch.3]{carleson2013complex}, \cite[§3-5]{milnor2011dynamics}, \cite[Ch.3-4]{beardon2000iteration}.
\begin{enumerate}
    \item \underline{Fact 1:} $J(g)$ is closed (non-empty if $g$ is not a linear function).
    \item \underline{Fact 2:} The set of points $w\in J(g)$ such that the orbit $\{g^{\circ n}(w),~n\geq0\}$ is dense in $J(g)$ has full measure in $J(g)$.
    \item \underline{Fact 3:} Given any $w\in J(g)$ and any neighborhood $U$ of $w$, the set $\cup_{n\geq0} g^{\circ n}(U)$ omits at most two points of $\mathbb{\hat{C}}$ if $g$ is a rational function, and at most one point of $\mathbb{C}$ if $g$ is a polynomial or a transcendental entire function. The omitted values are known as exceptional values, which always lie in the Fatou set $F(g)$; here $F(g):=\mathbb{\hat{C}}\setminus J(g)$ if $g$ is a rational function, and $F(g):=\mathbb{C}\setminus J(g)$ if $g$ is a transcendental entire function.
    \item \underline{Fact 4:} Given $w\in J(g)$ and any point $w_0$ that is not an exceptional value, $w$ is a limit point of $\mathbf{L}:=\{(g^{-1})^{\circ n}(w_0),n\geq0\}$ (of any branches).
    \item \underline{Fact 5:} Given any $w_0\in J(g)$ that is not an exceptional value, the set $\mathbf{L}$ is dense in $J(g)$. For every $w\in J(g)$ outside a set of measure zero, the orbit $\{g^{\circ n}(w),n\geq0\}$ is dense in $J(g)$.
\end{enumerate}

\begin{definition}
\label{def:nev:5}
Let $f$ be a function defined on a domain $D$, except on some countable set in the interior of $D$. If $f$ is analytic at a point $z_0\in \mathbb{C}$, then $z_0$ is said to be a regular point of $f$. If none of the points on $\partial D$, the boundary of $D$, is regular, then $\partial D$ is called the natural boundary of $f$. For a multivalued $f$, we say that $\partial D$ is a natural boundary of $f$ if no branch of $f$ can be continued analytically, along a path in $D$, to a point of $\partial D$.
\end{definition}

The following definition will be adopted in the proof of Theorem \ref{thm:nev:10}.

\begin{definition}
\label{def:nev:6}
Let $g$ and $z_0$ be as in Theorem \ref{thm:nev:10} below, and let $y$ be a solution of $L[y]=y(g(z))$ near $z_0$ that is either analytic at $z_0$ or has a pole at $z_0$. We denote by $y_0$ the branch of $y$ at $z_0$, and we continue $y_0$ analytically along paths in $A_{z_0}^0$ starting from $z_0$. The branches obtained in this way are denoted by $y_I$, where $I$ is an index, and we use the same notation for the Riemann sheet on which $y_I$ is defined.
\begin{enumerate}
    \item Suppose that $y_0$ has a singularity in $A_{z_0}^0\setminus\{z_0\}$. A singularity $w_0$ of $y_0$ nearest to $z_0$ is called a \emph{stem} of $y_0$; here we assume that $y_0$ is regular at $g(w_0)$ (this holds, for instance, for $g(z)=z^2$ and $z_0=0$, since $|w_0^2|<|w_0|$). More generally, a singularity $w$ of a sheet $y_J$ is called a stem if $L[y_J]=y_I(g(z))$ near $w$ for a sheet $y_I$ that is regular at $g(w)$; in other words, the singularity at $w$ is created by solving $L[y]=y_I(g(z))$, and it is not inherited from a singularity of $y_I$ at $g(w)$.
    \item Let $w$ be a stem of $y_J$, with $L[y_J]=y_I(g(z))$ near $w$ as in (1). Continuing $y_J$ around $w$ gives the sheets $y_{J_1},y_{J_2},\dots$ (there may be only one, for instance when $w$ is a pole). Since $y_I(g(z))$ is single-valued near $w$, each of them satisfies $L[y_{J_k}]=y_I(g(z))$ near $w$. We call $y_I$ the \emph{predecessor sheet}, and $y_{J_1},y_{J_2},\dots$ its \emph{successor sheets} at $w$. For a stem $w_0$ of $y_0$ as in (1), the predecessor sheet is $y_0$ itself.
    \item The successor sheets of $y_0$ are called the \emph{first generation sheets}. If $y_J$ is a sheet of the $k$-th generation, then its successor sheets are called the \emph{$(k+1)$-th generation sheets}.
\end{enumerate}
\end{definition}

\begin{theorem}
\label{thm:nev:10}
Let $g$ be either a polynomial of degree $\mu\geq2$ or a transcendental entire function, with an attracting fixed point $z_0$. Assume further that each $z\in J(g)$ has a neighborhood $U_z$ such that $\cup_{n\geq0}g^n(U_z)$ is either $\mathbb{C}$ or $\mathbb{C}\setminus\{z_0\}$.
Suppose that $y$ is a meromorphic solution of $L[y]=y(g(z))$ in a neighborhood of $z_0$, where $L$ is as in Theorem \ref{thm:nev:9}, and that $\mu\geq \tau$ when $g$ is a polynomial. If $y$ is transcendental, then the analytic continuation of $y$ on any Riemann sheet cannot be extended to any point of $\partial A_{z_0}^0$.
\end{theorem}

\begin{cor}
\label{cor:nev:2}
Let $g$, $z_0$, $y$ and $L$ be as in Theorem \ref{thm:nev:10}, and assume in addition that each $z\in J(g)$ has a neighborhood $U_z$ such that $\cup_{n\geq0}g^n(U_z)=\mathbb{C}\setminus\{\acute{z}\}$ for some $\acute{z}\neq z_0$. Then the following hold.
\begin{enumerate}
    \item If $y$ has a pole at $z_0$, then the conclusion of Theorem \ref{thm:nev:10} still holds.
    \item If $y$ is analytic at $z_0$, then either the conclusion of Theorem \ref{thm:nev:10} holds, or $y$ is holomorphic on $\mathbb{C}\setminus\{\acute{z}\}$ and $\acute{z}$ is an essential singularity of $y$.
    \item In both cases, if the conclusion of Theorem \ref{thm:nev:10} holds and $y$ is transcendental, then $y$ continues to a Riemann surface lying over $A_0^0$ minus a discrete set, and $y$ cannot be extended to $\partial A_{z_0}^0$ on any Riemann sheet.
\end{enumerate}
\end{cor}

\begin{proof}[Proof of Theorem \ref{thm:nev:10}]
We can assume that $z_0=0$. Theorem \ref{thm:nev:9} shows that the Laurent series of $y$ at $0$ has a radius of convergence $0<R<\infty$. So there is a point $c_0\in C(0,R)$ such that $y$ is singular at $c_0$. If $y$ can be continued such that $y$ is analytic at a point $c\in J(g)$, then there exists a small disk $D(c,\epsilon)$ on which $y$ is analytic. From Fact 4 (stated below Definition \ref{def:nev:4}), we find that $y$ is analytic on $\mathbb{C}\setminus\{z_0\}$. This shows that $y$ is meromorphic on $\mathbb{C}$, which contradicts Theorem \ref{thm:nev:9}. Hence, $y$ cannot be developed at any point of $J(g)$. So the point $c_0$ must be in $\overline{A_0^0}$. If $c_0\in\partial A_0^0$, we continue $y$ through $A_0^0$. If there are no other singular points, then $y$ is single-valued in $A_0^0$. By the above argument, $\partial A_0^0$ is a natural boundary of $y$. If there exists a singular point $c_1\in A_0^0$ (possibly $c_0=c_1$), then $y$ is singular on $\{g^{-\circ n}(c_1),~n\geq0\}$, which accumulates at every point of $\partial A_0^0$. This shows that $\partial A_0^0$ is the natural boundary of $y$. If none of the points $\{g^{-\circ n}(c_1),~n\geq0\}$ are branched, then $y$ is single-valued. Now we consider the case when one of these points is branched; we may assume that $c_1$ is branched. Then at $c_1$, $y$ yields the sheets $y_i$, where $y_0$ is the predecessor sheet and the rest are the subsequent successor sheets (see Definition \ref{def:nev:6}). We also have $L[y_i]=y_0(g(z))$, which shows that the $y_i$ are also branched at $\{g^{-\circ n}(c_1),~n\geq0\}$; hence each $y_i$ admits $\partial A_0^0$ as the natural boundary. From there, the successor sheets $y_{ij}$ of each $y_i$ also satisfy $L[y_{ij}]=y_i(g(z))$, which shows that $g^{-\circ n}(c_1),~n\geq1$, are branch points of $y_{ij}$. Hence, $\partial A_0^0$ is the natural boundary of $y_{ij}$. Repeating this argument shows that the successor sheets arising from the branch points $g^{-\circ n}(c_1)$ admit $\partial A_0^0$ as the natural boundary. These sheets, say $y_{ij}$, could be branched at other points not in $\{g^{-\circ n}(c_1),~n\geq0\}$; we may assume that such a point is $w_0$. The successor sheets developed from the point $w_0$, denoted by $\tilde{y}_{ij}$, satisfy $L[\tilde{y}_{ij}]=y_i(g(z))$. This shows that the points of the set $\{g^{-\circ n}(c_1),~n\geq N\}$, for large enough $N$, are also branch points of $\tilde{y}_{ij}$. Hence, $\tilde{y}_{ij}$ has the natural boundary $\partial A_0^0$.

To prove the last statement, note that when we solve $\tilde{y}_{i}$ from $L[\tilde{y}_{i}]=y(g(z))$, there may be some discrete points where the solution is undefined. When we continue $\tilde{y}_{i}$ from a neighborhood of $z_0$, we use $L[\tilde{y}_{i}]=y(g(z))$ to solve for $\tilde{y}_{i}$. This neighborhood lies in $A_0^0$ and none of $\tilde{y}_{i}$ can be developed on $\partial A_0^0$ as otherwise we can use $y(g(z))$ to iteratively show that $y$ is meromorphic on the complex plane, contradicting Theorem \ref{thm:nev:9}. In this procedure, there could be a singularity or an undefined point. For instance, if $L[y]=y'(z)+ay^2(z)$ and $y$ has a pole at $z_1$, then there could be a logarithmic branch point at $g^{-1}(z_1)$. These undefined points or singularities form a discrete set and could occur at any stage of the development of $y$ on any Riemann sheet. Assume that on $y_i$, the set of these points consists of the points $\tilde{w}_\beta$, where $\beta$ is an index. Then $y_i$ is not defined on $\{g^{-\circ n}(\tilde{w}_\beta),~n\geq0\}$ for any index $\beta$. This undefined set consists of discrete points and is inherited by the subsequent successor sheets of $y_i$. For other sheets, the argument is similar.
\end{proof}

\begin{remark}
\label{rem:nev:4}
Theorem \ref{thm:nev:10} does not state that $\partial A_{z_0}^0$ is a natural boundary of $y$, due to the complexity of $L$, unlike the case when $L$ is linear, which has been treated in \cite{marshall2002natural}. However, on any sheet there is indeed a natural boundary of $y$ which is contained in $\overline{A_{z_0}^0}$. In Section \ref{sec:fde}, we will provide more concrete results when $L[y]=y'+P(y(g(z)),y(z))$ where $P$ is a degree $2$ polynomial.
\end{remark}

\begin{proof}[Proof of Corollary \ref{cor:nev:2}]
When $y$ has a pole at $z_0$, we can modify the proof of Theorem \ref{thm:nev:10}. Again, we assume $z_0=0$. Since $0$ is not an exceptional value, the argument in Theorem \ref{thm:nev:10} still applies: if there is a point $c\in J(g)$ that is a regular point of $y$, i.e., $y$ is holomorphic on $U_c$, then $y$ is analytic on $\cup_{n\geq0}g^n(U_c)=\mathbb{C}-\{\Acute{z}\}$. Moreover, there exists $z\in U_c$ such that $g^{n_0}(z)=0$ and so $y$ is regular at $0$, contradicting the fact that $0$ is a pole of $y$. From there, we argue as in the proof of Theorem \ref{thm:nev:10}.

Now we consider the case where $y$ is analytic at $z_0=0$. We assume that the conclusion of Theorem \ref{thm:nev:10} does not hold. Now the function $y$ in the proof of Theorem \ref{thm:nev:10} is holomorphic everywhere except at $\acute{z}$. Since $y$ is single-valued on a punctured disk centered at $\acute{z}$, the point $\acute{z}$ is an (isolated) essential singularity.
\end{proof}

\section{Singularity structure of special solutions of the FDE (\ref{eq:intro:7})}
\label{sec:fde}

In this section, we discuss solutions of (\ref{eq:intro:7}) that have poles at $0$. There also exist solutions that are analytic at $0$, whose existence follows from \cite[Th.2.1]{oberg1971local}. However, our attention will be given to solutions with poles at $0$, and we will remark on the analogous results in the analytic cases. Theorem \ref{thm:nev:8} and Corollary \ref{cor:nev:1} show that there exists a solution $y$ of (\ref{eq:intro:7}) with a simple pole at $0$ and Theorem \ref{thm:nev:10} and Corollary \ref{cor:nev:2} will be used to show that $C(0,1)$ is a natural boundary; when $y$ is analytic at $0$with $b=-1,a=0$, the authors of \cite{marshall2005holomorphic} used the Hadamard gap theorem \cite[Ch.6,§6]{segal2007nine} to show that the analytic solution at $0$ has radius of convergence $1$ and that $C(0,1)$ is the natural boundary. In this paper, when $y$ has a pole at $0$, we only consider such solutions, which give the simplest description of the singularity structure; poles of higher order are discussed in Section \ref{sec:disc}. Thus
\begin{equation}
\label{eq:fde:1}
y=\frac{\theta_{-1}}{z}+\sum_{i=0}^\infty\theta_iz^i,\quad \theta_{-1}\neq0.
\end{equation}
By Theorem \ref{thm:nev:10}, if (\ref{eq:fde:1}) is transcendental, then its analytic continuation cannot be developed to any point of $\partial A_0^0=J(z^2)=C(0,1)$; for the map $z^2$, the points $0$ and $\infty$ are the exceptional values.
The main result is the following theorem.

\begin{theorem}
\label{thm:fde:1}
Let (\ref{eq:fde:1}) be the solution of (\ref{eq:intro:7}). Analytic continuation of (\ref{eq:intro:7}) leads to the following results:
\begin{enumerate}
    \item if $b=1$, then $a=0$, and either $y=\theta_{-1}/z$, or $y$ is a solution of (\ref{eq:intro:7}) with $\theta_0\neq0$, which is a single-valued transcendental function defined on $D(0,1)$.
    \item if $b\neq1$ and $b\neq(N+2)/2$ for all $N\in\mathbb{N}$, then $y=(1-b)/(az)$.
    \item if $b=(N+2)/2$ for some $N\in\mathbb{N}$, then either $y=(1-b)/(az)$, or $y=(1-b)/(az)-bz^{N}/a$, or $y=(1-b)/(az)+\sum_{j=N}^\infty \theta_jz^j$ with $\theta_N\neq0,~-b/a$, which is transcendental.
    \item Each transcendental solution can be continued meromorphically into the unit disk, as a possibly multivalued function, with the exception of some singularities, and each sheet has the natural boundary $C(0,1)$.
    \item Let $\tilde{r}$ be the radius of convergence of the analytic part of (\ref{eq:fde:1}), for transcendental $y$. If $\tilde{r}=1$, then $y$ is a meromorphic function on $D(0,1)$. If $\tilde{r}<1$, then $y$ is not single-valued; $y$ has logarithmic branch points and its Riemann surface has infinitely many sheets (see Theorem \ref{subsec:r<1thm:1}).
\end{enumerate}
\end{theorem}

\begin{proof}
By substituting (\ref{eq:fde:1}) into (\ref{eq:intro:7}), we obtain the recurrence relation. If $b=1$, we find easily that $a=0$. In this case, $\theta_{-1}$ is a parameter, and (\ref{eq:intro:7}) becomes $y'+y(z^2)=0$. It is easy to see that $y$ only has a pole at $z=0$; otherwise, if $z_0$ is a pole of $y$, then the sequence $\{z_0^{1/2^n},~n\geq0\}$ is a sequence of poles of $y$ accumulating at every point of $C(0,1)$. Hence, $y$ admits only a pole at $z=0$. The recurrence relation is $\theta_{2k+2}=0,~(2k+1)\theta_{2k+1}+\theta_k=0,~k\geq0$. Since $y$ has only a pole at $z=0$, if $y$ is rational, then $y=P(z)/z$ for some polynomial $P$. In this case, $\theta_k=0$ for all large $k$. However, from the recurrence relation, we see that this occurs only if $\theta_k=0$ for $k\geq0$, which corresponds to $y=\theta_{-1}/z$. For this not to occur, we must have $\theta_0\neq0$, and $y$ is transcendental. When $y$ is transcendental, we can see from $y'(z)=-y(z^2)$ that $y$ admits only a pole at $z=0$; otherwise, $z_0$ is a pole and we obtain a sequence $\{z_0^{2^n}\}$ of poles accumulating at $0$. Thus, from solving $y'(z)=-y(z^2)$, we find that $y$ is defined on $D(0,1)$ with only a pole at $z=0$. Hence, Theorem \ref{thm:nev:10} shows that $C(0,1)$ is a natural boundary of $y$.

Now we assume that $b\neq1$. It can be checked that $y=(1-b)/(az)$ is always a solution; hence, we assume that $y\neq(1-b)/(az)$ for the rest of the proof. We have the recurrence relations as follows: $\theta_{-1}=(1-b)/a,~\theta_0=0$ and
\begin{subequations}
\label{eq:fde:2}
{\begin{align}
\label{eq:fde:3}
(2k+2(1-b))\theta_{2k}+a\sum_{j=0}^{2k-1}\theta_{2k-1-j}\theta_j=0,\\
\label{eq:fde:4}
(2k+1+2(1-b))\theta_{2k+1}+a\sum_{j=0}^{2k}\theta_{2k-j}\theta_j+b\theta_k=0.
\end{align}}
\end{subequations}
If $n+2(1-b)\neq0,\forall n\geq1$, then $\theta_n=0,~n\geq0$, can be found recursively from (\ref{eq:fde:2}), and we again obtain $y=(1-b)/(az)$. Hence, we must have $N+2(1-b)=0$ for some $N\in\mathbb{N}$. In this case, we have $\theta_{0}=\cdots=\theta_{N-1}=0$ and $\theta_N$ is a parameter. When $\theta_N=0$, we obtain $\theta_n=0$ for all $n\geq0$, and $y=(1-b)/(az)$. Thus, we assume that $\theta_N\neq0$. If $y$ is rational, then similar arguments show that $y$ admits only a pole at $z=0$, and we obtain $\theta_k=0$ for all large $k$ and $y=P(z)/z$ for some polynomial $P$. Then
(\ref{eq:intro:7}) reduces to
\begin{equation}
\label{eq:fde:5}
zP'-P+aP^2+bP(z^2)=0.
\end{equation}
Suppose that $P(z)$ is a polynomial of degree $p$, so that $P(z)=\sum_{j=-1}^{p-1}\theta_{j}z^{j+1}$; substituting this into (\ref{eq:fde:5}) yields $\theta_{p-1}=-b/a$ and $\theta_{-1}=(1-b)/a$. From the coefficients of $z^j$ in (\ref{eq:fde:5}) for $j=2p,2p-1,\dots,p+1$, we also find successively that $\theta_{i-1}=0$ for $i=p-1,p-2,\dots,1$. Moreover, the coefficient of $z^p$ in (\ref{eq:fde:5}) gives $2(1-b)+1-p=0$, which implies $N=p-1$. Hence, $y=(1-b)/(az)-bz^{N}/a$, and this corresponds to $\theta_N=\theta_{p-1}=-b/a$. For $\theta_N\neq 0,~-b/a$, $y$ is a transcendental function. Theorems \ref{thm:nev:9} and \ref{thm:nev:10} (and the last part of the proof of the latter) assert that $y$ cannot be meromorphic and must admit $C(0,1)$ as a natural boundary, either as a single-valued function defined on $D(0,1)$ or on a Riemann surface lying over $D(0,1)$ with the exception of some discrete points on each Riemann sheet, such that $C(0,1)$ is a natural boundary of each Riemann sheet.

Now we prove the last statement. If $\tilde{r}=1$, we are done. Assume that $\tilde{r}<1$ and that $y$ is a single-valued meromorphic function defined on $D(0,1)$. In this case, $y$ has a pole at some point $z_0\in C(0,\tilde{r})$, and the pole must be simple; otherwise, if $z_0$ is a pole of order $\ell>1$, then $z_0^2$ is a pole of order $2\ell$, contradicting the definition of $\tilde{r}$. Similarly, if there is a pole at $z_0'$ of $y$ outside $\overline{D}(0,\tilde{r})$, the pole must be simple; otherwise, we obtain a sequence of poles $\{(z_0')^{2^n}\}$ accumulating at $0$, a contradiction. Hence, all poles of $y$ are simple. Consider the expansion of $y$ at $z_0$, which is $y(z)=c_{-1}/(z-z_0)+O(1)$. Then $y(z^2)=c_{-1}/[2\sqrt{z_0}(z-\sqrt{z_0})]+O(1)$.
Assume that the expansion of $y$ at $\sqrt{z_0}$ is $y(z)=d_{-1}/(z-\sqrt{z_0})+d_0+O(z-\sqrt{z_0})$. From (\ref{eq:intro:7}), we obtain $d_{-1}=1/a$ and $d_0=-bc_{-1}/(4\sqrt{z_0})$, which shows that $y'+ay^2=-bc_{-1}/[2\sqrt{z_0}(z-\sqrt{z_0})]+O(1)$. So a pole at $z_0$ gives rise to two additional poles at $\pm \sqrt{z_0}$. In this case, a stem pole is a point having the expansion $1/(a(z-z_0))+O(z-z_0)$. For the non-stem poles, it can be checked that if $y$ has a pole at $z_0$, then $y=1/(a(z-\sqrt{z_0}))-b/(4a\sqrt{z_0})+O(z-\sqrt{z_0})$. In this case, there are infinitely many poles. We will rule out this case in Theorem \ref{subsec:r<1thm:1} (Section \ref{subsec:r<1single}), and so $y$ is not single-valued. Hence, there is a pole $z_0$ of $y$ (on some Riemann sheet) such that $y$ is not meromorphic at a square root $\sqrt{z_0}$ of $z_0$. We solve for $y$ at $\sqrt{z_0}$ as follows. Near $z_0$, we write $y=Y/(z-z_0)$, where $Y$ is analytic at $z_0$ and $Y(z_0)\neq0$. Linearizing the Riccati equation (\ref{eq:intro:7}) by $y=u'/(au)$, we obtain $u''+abY(z^2)u/(z^2-z_0)=0$. The Fuchs indices of the Frobenius solutions at $\sqrt{z_0}$ are $0$ and $1$. Let $u_1$ be the solution corresponding to the index $1$; since $abY(z_0)\neq0$, the solution $u_0$ corresponding to the index $0$ contains a logarithmic term $c\,u_1\ln(z-\sqrt{z_0})$ with $c\neq0$; both $u_0$ and $u_1$ are analytic at $\sqrt{z_0}$. 
We write $u=\alpha u_0+\beta u_1$. Here, $\alpha\neq0$ as otherwise $y=\frac{u_1'}{au_1}$, which is meromorphic at $\sqrt{z_0}$. Winding $u$ $n$ times around $\sqrt{z_0}$ gives $u+2\pi i n\alpha c\,u_1$, and the corresponding functions $y=\frac{u'+2\pi i n\alpha c\,u_1'}{a(u+2\pi i n\alpha c\,u_1)}$ are distinct for each $n$, since the Wronskian of $u$ and $u_1$ does not vanish. 
Hence, $y$ admits a logarithmic branch point at $\sqrt{z_0}$, showing that the Riemann surface has infinitely many sheets. Finally, Corollary \ref{cor:nev:2} shows that the Riemann surface of $y$ lies over $D(0,1)$ minus a discrete set of points on each sheet, and each sheet has the natural boundary $C(0,1)$.

\end{proof}

Theorem \ref{thm:fde:1} shows that $y$ has $C(0,1)$ as a natural boundary. Theorem \ref{thm:fde:1}(5) shows that a transcendental function $y$ of the form (\ref{eq:fde:1}) is either single-valued and meromorphic on $D(0,1)$, or multivalued, according to whether $\tilde{r}=1$ or $\tilde{r}<1$; Theorem \ref{subsec:r<1thm:1} in Section \ref{subsec:r<1single} will complete the proof of Theorem \ref{thm:fde:1}(5). We prove that both cases $\tilde{r}=1$ and $\tilde{r}<1$ occur for each $a\neq0$ and $b=(N+2)/2$, $N\in\mathbb{N}$ in Sections \ref{subsec:fde:1} and \ref{subsec:fde:2}. When $\tilde{r}<1$, the Riemann surface of $y$ has infinitely many sheets and a description of the singularity structure will be given at the end of Section \ref{subsec:fde:2}.

\subsection{The Case $\tilde{r}<1$ cannot admit non-constant single-valued solutions}\label{subsec:r<1single}

Here, we prove that, in Theorem \ref{thm:fde:1}, when $\tilde{r}<1$, $y$ cannot be single-valued. On the circle of convergence $C(0,\tilde{r})$, $y$ has a pole at $z_0$. Assume that $y$ is single-valued and meromorphic on $D(0,1)$; then we see that $z_0^{1/2^{k}}$ (for all branch choices) are also poles. There are two types of Laurent series about $z_1\in D(0,1)\setminus\{0\}$:
\begin{align}
    \label{subsec:r<1singleeq:1}
    y(z)&=\frac{1}{a(z-z_1)}+O(z-z_1),\\
    \label{subsec:r<1singleeq:2}
    y(z)&=\frac{1}{a(z-z_1)}-\frac{b}{4az_1}+O(z-z_1).    
\end{align}
Poles $z_1$ satisfying \eqref{subsec:r<1singleeq:1} are called stem poles (Definiton \ref{def:nev:6}), and it can be checked that $z_1^2$ is not a pole; for instance, $z_0$ is a stem. Otherwise, $z_1$ satisfies \eqref{subsec:r<1singleeq:2} and $z_1^2$ is a pole; in other words, in this case $z_1$ is a pole resulting from a predecessor pole $z_1^2$. Here we do not know how many stems there are, but the stems must be isolated, so that they do not accumulate inside $D(0,1)$. We denote by $R$ the set of non-zero stems, and by $P$ the set of all poles except $0$. Now we normalize $y$ and linearize the equation \eqref{eq:intro:7}. We set $x=ay-(1-b)/z$ so that $x$ has no pole at $0$. Then, \eqref{eq:intro:7} becomes
\begin{equation}
     \label{subsec:r<1singleeq:3}
    x'=-x^2+\eta,
\end{equation}
where $\eta(z)=-2(1-b)x(z)/z-bx(z^2)$. Let $X=\exp\int_0^zx(s)ds$; then the zeros of $X$ are the poles of $x$. The ODE for $X$ is
\begin{equation}\label{subsec:r<1singleeq:3.1}
    X''+\frac{\kappa}{z}X'=SE,\quad \kappa=\frac{4-3b}{2},
\end{equation}
where $S=bx(z)/(2z)-bx(z^2)$. The function $S$ is holomorphic on $D(0,1)\setminus(R\cup\{0\})$; basically, the poles of $S$ are the stem poles. Now we prove the main result of this section, which is that $y$ cannot be single-valued when $\tilde{r}<1$. 

\begin{theorem} \label{subsec:r<1thm:1}
    Assume that $\tilde{r}<1$, then $y$ cannot be single-valued on $D(0,1)$.
\end{theorem}

To prove Theorem \ref{subsec:r<1thm:1}, we will estimate $N(r,1/X)$ in two different ways. We recall that the zeros of $X$ are exactly the elements of $P$. From $z_0\in C(0,\tilde{r})$, we immediately get a tree of poles $z_0^{1/2^k}$. For the $1/2^k$-roots, there are $2^k$ branches, which contribute $2^k\frac{\ln1/\tilde{r}}{2^k}=\ln1/\tilde{r}$ to $N(1,1/X)$. Thus,
\begin{equation}\label{subsec:r<1singleeq:4}
    N\left(1,\frac{1}{X}\right)=\lim_{r\to1^-}N\left(r,\frac{1}{X}\right)\geq\lim_{r\to1^-}\sum_{k\in\mathbb{N}}\ln\frac{1}{\tilde{r}}=\infty.
\end{equation}
However, in the following series of lemmas, we will show that $N(1,1/X)$ is finite.

First, we prove a Gronwall-type estimate of $N(r,1/X)$ by $m(r,X)$ for $1/2<r<1$, as in \cite{HeittokangasKorhonenRattya2009growth,Grohn2018slowly}.
\begin{lemma}\label{subsec:r<1characteristicN,T}
    For $1/2<r<1$, we have
    \begin{equation}\label{subsec:r<1characteristicN,Teq:1}
        \begin{aligned}
        N\left(r,\frac{1}{X}\right)\leq T(r,X)&=m(r,X)\\&\leq O(1)+O(1)\iint_{|z=\tau e^{i\phi}|\in(1/2,r)}(r-\tau)|S(\tau e^{i\phi})|d\tau d\phi,    
        \end{aligned}
    \end{equation}
    where $P$ is the set of poles of $x$ (equivalently, the zeros of $X$).
\end{lemma}
\begin{proof}
    First, we note that the set of $\phi$ for which the ray $\{z=\tau e^{i\phi},~\tau\in(1/2,r)\}$ contains a stem has measure zero; otherwise, there would be stems accumulating in $D(0,1)$ (in the limit direction $\phi_0\in[0,2\pi]$). Now we fix an angle $\phi$ and may assume that the ray contains no stem, which implies that $S$ is holomorphic on this ray; the set of measure zero does not contribute to the RHS of \eqref{subsec:r<1characteristicN,Teq:1}. In other words, $S(\tau e^{i\phi})$ is continuous for $\tau\in(1/2,r)$. We set $\tilde{X}(\tau)=X(\tau e^{i\phi})$. From \eqref{subsec:r<1singleeq:3.1}, we have $(\tau^{\kappa}\tilde{X}')'=\tau^{\kappa}e^{i2\phi}S(\tau e^{i\phi})\tilde{X}(\tau)$. We set $r_0=1/2$. So for $r_0\leq s\leq t\leq r$, we may integrate twice to obtain
    \begin{equation}
        \label{subsec:r<1characteristicN,Teq:2}
        \begin{aligned}
        \tilde{X}(t)&=\tilde{X}(r_0)+\tilde{X}'(r_0)\int_{r_0}^t\frac{r_0^\kappa}{s^\kappa}ds+\int_{r_0}^t\int_{r_0}^{s}\frac{\tau^\kappa}{s^\kappa}e^{2i\phi}S(\tau e^{i\phi})\tilde{X}(\tau)d\tau ds\\
        &=\tilde{X}(r_0)+O(1)\tilde{X}'(r_0)+\int_{r_0}^t\int_{\tau}^{t}\frac{\tau^\kappa}{s^\kappa}ds\, e^{2i\phi}S(\tau e^{i\phi})\tilde{X}(\tau) d\tau.
        \end{aligned}
    \end{equation}
    Since $|\tau^\kappa/s^\kappa|\leq2^{|\kappa|}$ for $1/2\leq\tau\leq s\leq1$, and $t-\tau\leq r-\tau$, we get for $r_0\leq t\leq r$
    \begin{equation}\label{subsec:r<1characteristicN,Teq:3}
        |\tilde{X}(t)|\leq O(1)+O(1)\int_{1/2}^t(r-\tau)|S(\tau e^{i\phi})||\tilde{X}(\tau)| d\tau,
    \end{equation}
    which is a specific form of \cite[Eq. (2.1)]{HeittokangasKorhonenRattya2009growth}. The rest of the proof is similar to \cite[Thm.1]{Grohn2018slowly}, where we apply Gronwall's inequality \cite[Lemma 5.10]{laine93} to obtain
    \begin{equation}\label{subsec:r<1characteristicN,Teq:4}
        |X(te^{i\phi})|=|\tilde{X}(t)|\leq O(1)\exp\{O(1)\int_{1/2}^t(r-\tau)|S(\tau e^{i\phi})|d\tau\}.
    \end{equation} 
    We apply $\ln^+$ to \eqref{subsec:r<1characteristicN,Teq:4} and average over $\phi\in[0,2\pi]$ to obtain
    \begin{equation}
    \begin{aligned}
        m(r,X)\leq O(1)+O(1)\iint_{|z=\tau e^{i\phi}|\in(1/2,r)}(r-\tau)|S(\tau e^{i\phi})|d\tau d\phi.
    \end{aligned}    
    \end{equation}
\end{proof}

Now we need to estimate $S(z)$ to show that the RHS of \eqref{subsec:r<1characteristicN,Teq:1} is bounded. To do so, we will prove Lemma \ref{subsec:r<1rescaling}, an analogue of the rescaling lemma \cite{Zalcman1975heuristic,Zalcman1998normal}, which has been used in \cite{steinmetz2002value,shimomura2003growth} to approximate the zeros and poles of the Painlev\'e transcendents. Once we have Lemma \ref{subsec:r<1rescaling}, we can uniformly estimate the number of poles of $x$ at a small scale in Lemma \ref{subsec:r<1numberofpoles}. These two lemmas will show that the RHS of \eqref{subsec:r<1characteristicN,Teq:1} is bounded.

\begin{lemma}\label{subsec:r<1rescaling}
There exist positive numbers $M,M'$ (depending on $y$) such that for all $v\in[0,1)$, we have
\begin{equation}\label{subsec:r<1rescalingeq:1}
    |x(z)|\min\{(1-v)-|z|,dist(z,P)\}\leq M, \quad z\in D(0,1-v)\setminus P
\end{equation}    
and 
\begin{equation}\label{subsec:r<1rescalingeq:2}
    |S(z)|\min\{(1-v)-|z|,dist(z,P)\}\leq M', \quad \frac{1}{2}<|z|<1-v,~z\notin P.
\end{equation}
\end{lemma}
\begin{proof}
    We fix $v\in(0,1)$ (the case $v=0$ then follows by letting $v\to0^+$) and denote
    \[
    D_v(z)=\min\{(1-v)-|z|,dist(z,P)\},\quad F_v(z)=|x(z)|D_v(z).
    \]
    Here, $F_v$ is continuous on $D(0,1-v)\setminus P$. Since $|x(z)||z-p|\to1$ when $z$ approaches $p\in P$, $F_v$ can be extended continuously to $\overline{D}(0,1-v)$, and $F_v(z)=0$ for all $z\in C(0,1-v)$. Let $M_v:=\max\{F_v(z)\}$. We see that if $M_v>1$, then a maximum point $z_v$ of $F_v$ can be neither a pole nor on $C(0,1-v)$. Assume, to the contrary, that $\sup_{v\in(0,1)}M_v=\infty$; then there exists a sequence $v_k$ such that $M_k:=M_{v_k}$ (written for short) increases to infinity. We denote by $z_k$ the maximum points and set $\Lambda_k=|x(z_k)|$. So $\Lambda_k=M_k/D_{v_k}(z_k)\geq M_k\to\infty$. Moreover, $x$ has no poles in $D(z_k,D_{v_k}(z_k))$ since $D_{v_k}(z_k)\leq dist(z_k,P)$ by definition.
    
    We note that only finitely many $z_k$ can lie in $D(0,\tilde{r}/2)$, as otherwise $\Lambda_k\leq\max_{|z|=\tilde{r}/2}|x(z)|$ would contradict the fact that $\Lambda_k\to\infty$. So we may assume that $|z_k|\geq\tilde{r}/2$ for all $k$. We set $d_k=\min\{D_{v_k}(z_k)/2,|z_k|/2\}$ and $B_k=D(z_k,d_k)$. Then for all $z\in B_k$, we have $|D_{v_k}(z)-D_{v_k}(z_k)|\leq|z-z_k|<d_k\leq D_{v_k}(z_k)/2$. Thus, $D_{v_k}(z)\geq D_{v_k}(z_k)-D_{v_k}(z_k)/2\geq D_{v_k}(z_k)/2$ for all $z\in B_k$. Thus, from the definition of $M_k$, we get for all $z\in B_k$
    \begin{equation}\label{subsec:r<1rescalingeq:3}
        |x(z)|\leq\frac{M_k}{D_{v_k}(z)}\leq\frac{2M_k}{D_{v_k}(z_k)}=2\Lambda_k.
    \end{equation} 
    Recall that $B_k$ contains no poles ($B_k\subset D(z_k,D_{v_k}(z_k))$); hence $z^2$ is not a pole for any $z\in B_k$, and we obtain
    \begin{equation}\label{subsec:r<1rescalingeq:4}
        |x(z^2)|\leq \frac{M_k}{D_{v_k}(z^2)}.
    \end{equation}
    Let $p_{z^2}\in P$ be a pole nearest to $z^2$ ($p_{z^2}$ need not be unique), and let $\sqrt{p_{z^2}}$ be the square root that is nearer to $z$ than $-\sqrt{p_{z^2}}$. Then the angle between $\overline{0z}$ and $\overline{0\sqrt{p_{z^2}}}$ is acute. So $|z+\sqrt{p_{z^2}}|\geq |\sqrt{p_{z^2}}|\geq \sqrt{\tilde{r}}$ and $dist(z,P)\leq |z-\sqrt{p_{z^2}}|=|z^2-p_{z^2}|/|z+\sqrt{p_{z^2}}|\leq dist(z^2,P)/\sqrt{\tilde{r}}$. Since $(1-v_k)-|z|^2\geq(1-v_k)-|z|\geq\sqrt{\tilde{r}}((1-v_k)-|z|)$, we obtain 
    \begin{equation}\label{subsec:r<1rescalingeq:5}
    D_{v_k}(z^2)=\min\{1-v_k-|z^2|,dist(z^2,P)\}\geq\sqrt{\tilde{r}}\min\{1-v_k-|z|,dist(z,P)\}=\sqrt{\tilde{r}}D_{v_k}(z).    
    \end{equation}
    The inequality \eqref{subsec:r<1rescalingeq:5} is also true for all $z\in D(0,1)$. Thus, \eqref{subsec:r<1rescalingeq:4} and \eqref{subsec:r<1rescalingeq:5} show that
    \begin{equation}\label{subsec:r<1rescalingeq:6}
        |x(z^2)|\leq \frac{M_k}{D_{v_k}(z^2)}\leq\frac{M_k}{\sqrt{\tilde{r}}D_{v_k}(z)}\leq\frac{2M_k}{\sqrt{\tilde{r}}D_{v_k}(z_k)}=\frac{2\Lambda_k}{\sqrt{\tilde{r}}},
    \end{equation}
    for $z\in B_k$. Thus, recalling that $|z_k|\geq\tilde{r}/2$, we find that for $z\in B_k$:
    \begin{equation}
        \begin{aligned}
        |\eta(z)|&=|\frac{-2(1-b)}{z}x(z)-bx(z^2)|\leq\frac{2|1-b|}{|z_k|-d_k}2\Lambda_k+\frac{2|b|}{\sqrt{\tilde{r}}}\Lambda_k\\
        &\leq\frac{2|1-b|}{|z_k|/2}2\Lambda_k+\frac{2|b|}{\sqrt{\tilde{r}}}\Lambda_k\leq\left(\frac{16|1-b|}{\tilde{r}}+\frac{2|b|}{\sqrt{\tilde{r}}}\right)\Lambda_k.
        \end{aligned}
    \end{equation}
    Now we define the scaling sequence
    \[
    x_k(\zeta)=\frac{1}{\Lambda_k}x(z_k+\frac{\zeta}{\Lambda_k}),
    \]
    which is defined for all $|\zeta|<\Lambda_kd_k$. Here, we see that $\Lambda_kd_k=\min\{M_k/2,\Lambda_k|z_k|/2\}\geq\min\{M_k/2,M_k\tilde{r}/4\}\to\infty$. Now we fix the unit disk $D(0,1)$ and only consider those $x_k$ with $\Lambda_kd_k>1$. Since $x$ has no poles in $B_k$, $x_k$ is analytic on $|\zeta|<\Lambda_kd_k$ and $|x_k|=|x|/\Lambda_k\leq2$ (following from \eqref{subsec:r<1rescalingeq:3}) with $|x_k(0)|=1$. Hence, $\{x_k\}$ is uniformly bounded on $D(0,1)$, and by Montel's theorem, there is a subsequence $x_{k_1}$ that converges locally uniformly to a function $x_0$ holomorphic on $D(0,1)$. Applying the same argument to the subsequence $x_{k_1}$ on the domain $D(0,2)$, we get a further subsequence $x_{k_2}$ whose limit $x_0$ (by uniqueness) is now holomorphic on $D(0,2)$. Inductively (by a diagonal argument), we obtain $x_0$ as an entire function.
    From \eqref{subsec:r<1singleeq:3}, we obtain $x_k'=-x_k^2+\Lambda_k^{-2}\eta(z_k+\frac{\zeta}{\Lambda_k})$ with $|\Lambda_k^{-2}\eta(z_k+\frac{\zeta}{\Lambda_k})|\leq(\frac{16|1-b|}{\tilde{r}}+\frac{2|b|}{\sqrt{\tilde{r}}})\Lambda_k^{-1}\to0$ uniformly on $|\zeta|<\Lambda_kd_k$. Hence, $x_0'=-x_0^2$, which has only constant entire solutions. So $x_0'=0$ and $x_0=0$, contradicting $|x_0(0)|=\lim_{k\to\infty}|x_{k_1}(0)|=1$. Hence, $\sup_{v}M_v<\infty$ and we set $M:=\max\{1,\sup_{v}M_v\}$, proving \eqref{subsec:r<1rescalingeq:1}. The relation \eqref{subsec:r<1rescalingeq:2} follows from \eqref{subsec:r<1rescalingeq:1} and \eqref{subsec:r<1rescalingeq:5}.
\end{proof}

\begin{lemma}\label{subsec:r<1numberofpoles}
Let $n_P(z,t)=\#P\cap D(z,t)$. Then
\begin{equation}\label{subsec:r<1numberofpoleseq:1}
    n_P(z,\frac{1-v-|z|}{4})\leq3M\left\{1+\sqrt{n_P\left(z,\frac{3(1-v-|z|)}{4}\right)}\right\},\quad |z|<1-v.
\end{equation}
Moreover, there exists a constant $M''>0$ such that
\begin{equation}\label{subsec:r<1numberofpoleseq:2}
    n_P\left(z,\frac{1-|z|}{4}\right)\leq M'',\quad z\in D(0,1).
\end{equation}
\end{lemma}
\begin{proof}
    We fix $z\in D(0,1-v)$ and the domain $U_z:=\{w|~\frac{1-v-|z|}{4}<|w-z|<\frac{1-v-|z|}{2}\}$
    Recall that the poles of $x$ are the elements of $P$ and that all the residues are $1$. Then
    \begin{equation}\label{subsec:r<1numberofpoleseq:3}
        n_P\left(z,\frac{1-v-|z|}{4}\right)\leq n_P(z,t)= \frac{1}{2\pi i}\oint_{|w-z|=t}x(w)dw\leq\frac{1}{2\pi}\int_{|w-z|=t}|x(w)||dw|,
    \end{equation}
    for $t\in(\frac{1-v-|z|}{4},\frac{1-v-|z|}{2})$.
    Integrating \eqref{subsec:r<1numberofpoleseq:3} with respect to $t$ yields
    \begin{equation}\label{subsec:r<1numberofpoleseq:4}
        \begin{aligned}
        &\frac{1-v-|z|}{4}n_P\left(z,\frac{1-v-|z|}{4}\right)\\
        \leq&\frac{1}{2\pi}\iint_{U_z}|x|dA\\
        \leq&\frac{1}{2\pi}\iint_{U_z}\frac{M}{D_v(w)}dA\leq\frac{M}{2\pi}\iint_{U_z}\left(\frac{1}{1-v-|w|}+\frac{1}{dist(w,P)}\right)dA,    
        \end{aligned}
    \end{equation}
    where the second-to-last inequality follows from \eqref{subsec:r<1rescalingeq:1}; the points $w\in P$ will be omitted once we change to polar coordinates below. We note that $|w-z|<\frac{1-v-|z|}{2}$ implies $1-v-|w|\geq 1-v-|z|-\frac{1-v-|z|}{2}=\frac{1-v-|z|}{2}$; hence 
    \begin{equation}\label{subsec:r<1numberofpoleseq:4.1}
    \iint_{U_z}\frac{dA}{1-v-|w|}\leq3\pi\left(\frac{1-v-|z|}{4}\right)^2\times\frac{2}{1-v-|z|}=\frac{3\pi(1-v-|z|)}{8}    
    \end{equation}
    where $3\pi(\frac{1-v-|z|}{4})^2$ is the area $|U_z|$ of $U_z$. So it remains to estimate the integral of $1/dist(w,P)$ in \eqref{subsec:r<1numberofpoleseq:4}. For each $w$, we denote by $p_w$ a pole nearest to $w$. If $p_w\notin D(z,\frac{3(1-v-|z|)}{4})$, then 
    \[
    \frac{3(1-v-|z|)}{4}\leq|z-p_w|\leq|w-p_w|+|z-w|\leq|w-p_w|+\frac{1-v-|z|}{2}.
    \]
    Then $|w-p_w|\geq\frac{1-v-|z|}{4}$ and 
    \begin{equation}\label{subsec:r<1numberofpoleseq:5}
    \iint_{U_z\cap\{p_w\notin D(z,\frac{3(1-v-|z|)}{4})\}}\frac{dA}{dist(w,P)}\leq 3\pi\left(\frac{1-v-|z|}{4}\right)^2\frac{4}{1-v-|z|}=\frac{3\pi(1-v-|z|)}{4}.
    \end{equation}
    For each $p\in P\cap D(z,\frac{3(1-v-|z|)}{4})$, we denote $V_{p}=\{w\in U_z|~ p_w=p \}$. By the rearrangement inequality\footnote{This is a generalization of the classical Hardy--Littlewood inequality \cite{hardylittlewood1948rearrangements,brascamplieb1974rearrangement}} \cite[Thm.3.4]{liebloss2001analysis}, we obtain
    \begin{equation}\label{subsec:r<1numberofpoleseq:6}
        \iint_{V_p}\frac{dA}{|w-p|}\leq\iint_{D(p,R_p)}\frac{dA}{|w-p|}=\int_0^{2\pi}\int_0^{R_p}d\rho d\theta=2\pi R_p=2\sqrt{\pi|V_p|}.
    \end{equation}
    Here, $R_p$ is chosen so that the area of the disk of radius $R_p$ is the same as the area $|V_p|$. By summing \eqref{subsec:r<1numberofpoleseq:6} over all $p\in D(z,\frac{3(1-v-|z|)}{4})$, we get
    \begin{equation}\label{subsec:r<1numberofpoleseq:7}
    \begin{aligned}
    \sum_{p}\iint_{V_p}\frac{dA}{|w-p|}&\leq\sum_p2\sqrt{\pi|V_p|}\leq2\sqrt{\pi}\sqrt{\sum_{p}|V_p|\sum_{p}1}\\&\leq2\sqrt{\pi}\sqrt{|U_z|n_P\left(z,\frac{3(1-v-|z|)}{4}\right)}\\&=\frac{\sqrt{3}\pi(1-v-|z|)}{2}\sqrt{n_P\left(z,\frac{3(1-v-|z|)}{4}\right)}.    
    \end{aligned}    
    \end{equation}
    Thus, \eqref{subsec:r<1numberofpoleseq:4},\eqref{subsec:r<1numberofpoleseq:4.1},\eqref{subsec:r<1numberofpoleseq:5}, and \eqref{subsec:r<1numberofpoleseq:7} yield 
    \[
    \begin{aligned}
    n_P\left(z,\frac{1-v-|z|}{4}\right)&\leq M\left\{\frac{9}{4}+\sqrt{3}\sqrt{n_P\left(z,\frac{3(1-v-|z|)}{4}\right)}\right\}\\
    &\leq 3M\left\{1+\sqrt{n_P\left(z,\frac{3(1-v-|z|)}{4}\right)}\right\}.    
    \end{aligned}
    \] 

    To prove \eqref{subsec:r<1numberofpoleseq:2}, we cover $D(z,\frac{3(1-v-|z|)}{4})$ by small enough disks with the same radius $\frac{c(1-v-|z|)}{4}$. For all $z\in D(0,1-v)$, at most $C$ such disks are needed: we take a maximal set of points $z_j\in D(z,\frac{3(1-v-|z|)}{4})$ whose mutual distances are at least $\frac{c(1-v-|z|)}{4}$. The disks $D(z_j,\frac{c(1-v-|z|)}{8})$ are disjoint and lie in $D(z,(\frac{3}{4}+\frac{c}{8})(1-v-|z|))$, so comparing areas shows that there are at most $C:=(6/c+1)^2$ such points, and by maximality the disks $D(z_j,\frac{c(1-v-|z|)}{4})$ cover $D(z,\frac{3(1-v-|z|)}{4})$. Each center $z_j$ of the small circle satisfies $|z-z_j|\leq\frac{3(1-v-|z|)}{4}$ and so $ 1-v-|z_j|\geq \frac{1-v-|z|}{4}$. Thus, $D(z_j,\frac{c(1-v-|z|)}{4})\subset D(z_j,c(1-v-|z_j|))$ and we may choose $c\leq1/4$ so that $D(z_j,\frac{c(1-v-|z|)}{4})\subset D(z_j,\frac{1-v-|z_j|}{4})$.
    We set $S_v:=\sup_{|w|<1-v}n_P(w,\frac{1-v-|w|}{4})$, which is finite for $v\in(0,1)$, since $P\cap\overline{D}(0,1-v)$ is finite. Thus we obtain $n_P(z,\frac{3(1-v-|z|)}{4})\leq CS_v$. Using \eqref{subsec:r<1numberofpoleseq:1} and taking the supremum over $|z|<1-v$, we obtain
    \[
        S_v\leq 3M(1+\sqrt{CS_v}),
    \]
    which shows (since $M\geq1$ and $C\geq1$) that $S_v\leq(3M\sqrt{C}+1)^2=:M''$ for all $v\in(0,1)$. Hence, \eqref{subsec:r<1numberofpoleseq:2} follows by letting $v\to0^+$.
\end{proof}

Now we prove Theorem \ref{subsec:r<1thm:1}.
\begin{proof}[Proof of Theorem \ref{subsec:r<1thm:1}]
    From the RHS of (\ref{subsec:r<1characteristicN,Teq:1}) in Lemma \ref{subsec:r<1characteristicN,T} and \eqref{subsec:r<1rescalingeq:2} in Lemma \ref{subsec:r<1rescaling}, we obtain
    \begin{equation}\label{subsec:r<1thm:1eq:1}
        \begin{aligned}
        &\iint_{|z=\tau e^{i\phi}|\in(1/2,r)}(r-\tau)|S(\tau e^{i\phi})|d\tau d\phi\leq\iint_{|z=\tau e^{i\phi}|\in(1/2,r)}(r-\tau)|S(\tau e^{i\phi})|2dA\\
        \leq&2M'\iint_{|z=\tau e^{i\phi}|\in(1/2,r)}\left(\frac{r-\tau}{1-|z|}+\frac{(r-\tau)\chi_{dist(z,P)<1-|z|}}{dist(z,P)}\right) dA\\
        \leq&2M'\iint_{|z=\tau e^{i\phi}|\in(1/2,r)}\frac{1-|z|}{1-|z|}dA+2M'\iint_{|z=\tau e^{i\phi}|\in(1/2,r)}\frac{(r-\tau)\chi_{dist(z,P)<1-|z|}}{dist(z,P)} dA,      
        \end{aligned}
    \end{equation}
    where $\chi_A$ is a Dirichlet characteristic function on a set $A$. 
    If $|z-p_z|\geq\frac{1-|p_z|}{2}$, then $1-|z|\leq1-|p_z|+|z-p_z|\leq3|z-p_z|$, and so on this set
    \begin{equation}\label{subsec:r<1thm:1eq:2}
    \begin{aligned}
        \iint\frac{(r-\tau)dA}{dist(z,P)}\leq\iint\frac{(1-|z|)dA}{|z-p_z|}\leq\iint\frac{(3|z-p_z|)dA}{|z-p_z|}\leq3\pi.
    \end{aligned}    
    \end{equation}
    If $|z-p_z|<\frac{1-|p_z|}{2}$, then $r-|z|<1+|z-p_z|-|p_z|\leq\frac{3-3|p_z|}{2}$ and
    \begin{equation}\label{subsec:r<1thm:1eq:3}
    \iint_{|z-p_z|<(1-|p_z|)/2}\frac{(r-|z|)dA}{|z-p_z|}\leq O(1)(1-|p_z|)^2.    
    \end{equation}
    Summing \eqref{subsec:r<1thm:1eq:3} over $p_z\in P$ and combining with (\ref{subsec:r<1thm:1eq:1})-(\ref{subsec:r<1thm:1eq:2}), we obtain
    \begin{equation}\label{subsec:r<1thm:1eq:3.1}
    \begin{aligned}
     &\iint_{|z=\tau e^{i\phi}|\in(1/2,r)}(r-\tau)|S(\tau e^{i\phi})|d\tau d\phi\leq O(1)+O(1)\sum_{p\in P}(1-|p|)^2.    
    \end{aligned}    
    \end{equation}
    If we can show that $\sum_{p\in P}(1-|p|)^2<\infty$, then \eqref{subsec:r<1characteristicN,Teq:1} yields $N(1,1/X)=O(1)$ contradicting \eqref{subsec:r<1singleeq:4}. 
    
    To see that $\sum_{p\in P}(1-|p|)^2<\infty$, we divide the annulus $\{|z|\in(1/2,1)\}=\cup_{j=1}^\infty A_j,$ where $A_j:=\{z:~2^{-j-1}\leq1-|z|<2^{-j}\}$. Each $A_j$ can be covered by at most $C_12^j$ disks $D(w,\frac{1-|w|}{4})$; we cover the domain by squares of side length $2^{-j-5}$ and take the circumscribed disks of these squares. These disks with center $w_j$ have radius at most $\frac{1-|w_j|}{4}$ and so we may apply \eqref{subsec:r<1numberofpoleseq:2} in Lemma \ref{subsec:r<1numberofpoles}. Thus, each disk has at most $M''$ poles and so
    \[
    \sum_{p\in P}(1-|p|)^2\leq\sum_{1-|p|\geq1/2}(1-|p|)^2+M''\sum_{j\geq1}C_12^j\frac{1}{(2^j)^2}<\infty.
    \]
    This completes the proof of Theorem \ref{subsec:r<1thm:1}.
\end{proof}

\begin{remark}\label{rem:fde:r<1analytic}
The proof of Theorem \ref{subsec:r<1thm:1} does not depend on whether $y$ has a pole at $0$; only the choice of $x$ changes. If $y$ is analytic at $0$ (see Remark \ref{rem:fde:1}), we set $x=ay$. Then $x'=-x^2+\eta$ with $\eta(z)=-bx(z^2)$, and $X=\exp\int_0^zx(s)ds$ satisfies $X''+\frac{\kappa}{z}X'=SE$ with $\kappa=b/2$ and the same function $S=bx(z)/(2z)-bx(z^2)$. Lemmas \ref{subsec:r<1characteristicN,T}--\ref{subsec:r<1numberofpoles} and the proof of Theorem \ref{subsec:r<1thm:1} then go through without change.
\end{remark}

\subsection{Existence of the case $\tilde{r}=1$}
\label{subsec:fde:1}

We recall here that $b=(N+2)/2$ and $\theta_N$ is a parameter different from $0$ and $-b/a$. Setting $\beta_j=-a\theta_j$ in (\ref{eq:fde:2}), we obtain
\begin{subequations}
\label{eq:fde:6}
\begin{align}
\label{eq:fde:7}
&\beta_{2k}=\frac{1}{2k-N}\sum_{j=0}^{2k-1}\beta_{2k-1-j}\beta_j,\\
\label{eq:fde:8}
&\beta_{2k+1}=\frac{1}{2k+1-N}\sum_{j=0}^{2k}\beta_{2k-j}\beta_j-\frac{N+2}{2(2k+1-N)}\beta_k.
\end{align}
\end{subequations}
Since $\theta_i=0$ for each $i=0,\dots,N-1$, the only terms $\beta_j$ that could be non-zero are those with indices $j=i(N+1)-1$, for $i\geq0$.
We take the parameter $\theta_N$ so that $|\beta_N|\leq1$. For $N\geq2$, we will prove by induction that $|\beta_{i(N+1)-1}|\leq|\beta_N|$ for $i\geq1$. By the induction hypothesis, we obtain from (\ref{eq:fde:6}) the following
\begin{subequations}
\begin{align*}
|\beta_{i(N+1)-1}|&\leq\frac{1}{i(N+1)}\sum_{j=1}^i|\beta_{j(N+1)-1}\beta_{(i-j+1)(N+1)-1}|+\frac{N+2}{2(iN+i)}|\beta_N|\\
&\leq\frac{i|\beta_N|^2}{i(N+1)}+\frac{N+2}{2(N+1)i}|\beta_N|\leq\frac{N+4}{2(N+1)}|\beta_N|\leq|\beta_N|.
\end{align*}
\end{subequations}
This shows that $\sum_{i=0}^\infty |\beta_i||z|^i\leq|\beta_N|\sum_{i=0}^\infty |z|^i$, which converges for all $|z|<1$. For $N=1$, we alter the above argument slightly. We find that $|\beta_3|\leq|\beta_1|^2/2+3|\beta_1|/4\leq5|\beta_1|/4$ and $|\beta_5|=|\beta_1\beta_3|/2\leq5|\beta_1|/8$. Similarly, we have $|\beta_7|\leq|\beta_1|$. For $i\geq4$, we will prove by induction that $|\beta_{2i-1}|\leq|\beta_1|$. From (\ref{eq:fde:6}), we obtain
\begin{align*}
|\beta_{2i+1}|&\leq\frac{1}{2i}\sum_{j=1}^i|\beta_{2j-1}||\beta_{2(i-j+1)-1}|+\frac{3}{4i}|\beta_1|\\
&\leq\frac{(i-4)|\beta_1|^2+5|\beta_1|^2/2+5|\beta_1|^2/4}{2i}+\frac{3}{4i}|\beta_1|\leq\frac{4i+5}{8i}|\beta_1|\leq|\beta_1|.
\end{align*}
This again shows that $\tilde{r}\geq1$, and hence $\tilde{r}=1$ by Theorem \ref{thm:fde:1}(4).

From the proof of Lemma \ref{subsec:r<1rescaling}, we see that in the case where $\tilde{r}=1$, the argument still goes through, as there is no need to consider $dist(z,P)$. Thus, we still obtain $\eqref{subsec:r<1rescalingeq:1}$ and 
\begin{equation}
    \int_{0}^{2\pi}\ln^+|x(re^{i\theta})|d\theta\leq O(1)\int_0^{2\pi}\ln^+\frac{1}{1-|z|}d\theta=O(\ln\frac{1}{1-r}).
\end{equation}
Hence, we obtain the following theorem.
\begin{theorem}\label{thmorderr=1}
If $\tilde{r}=1$, then $T(r,y)=O\left(\ln\frac{1}{1-r}\right)$.    
\end{theorem}

\subsection{Existence of the case $\tilde{r}<1$}
\label{subsec:fde:2}

We will choose $\theta_N$ such that the $\beta_j$ are positive and $\beta_N\geq\alpha\xi N+4(N+2)$, where $\xi>1$ is a fixed positive number and $\alpha\geq7/2$. We will prove by induction that $\beta_{i(N+1)-1}\geq\alpha\xi^iiN+4(N+2)$. First, we find that
\begin{subequations}
\begin{align*}
\beta_{2N+1}&=\frac{1}{N+1}\beta_N^2-\frac{N+2}{2(N+1)}\beta_N=\frac{\beta_N}{N+1}\left(\beta_N-\frac{N+2}{2}\right)\\
&\geq\frac{1}{N+1}(\alpha\xi N+3(N+2))^2\geq\frac{\alpha^2\xi^2N^2}{N+1}+\frac{3\alpha(N+2)N}{N+1}\xi\geq2\alpha\xi^2N+4(N+2).
\end{align*}
\end{subequations}
Let $G(i)=\alpha\xi^iiN$. For $i\geq2$, we have
\begin{equation*}
\label{eq:fde:9}
\begin{aligned}
\beta_{(i+1)(N+1)-1}\geq\frac{1}{iN+i}\sum_{j=1}^i\beta_{j(N+1)-1}\beta_{(i-j+1)(N+1)-1}-\frac{\delta(N+2)}{i(N+1)}\beta_{\frac{(i+1)(N+1)-1}{2}},
\end{aligned}
\end{equation*}
where $\delta=1$ if $[(i+1)(N+1)-1]/2$ is a positive integer, and $\delta=0$ otherwise. Since $\beta_{i}^2-(N+2)\beta_i\geq(G(i)+3(N+2))^2$, we have
\begin{subequations}
\begin{align*}
\beta_{(i+1)(N+1)-1}&\geq\frac{1}{iN+i}\sum_{j=1}^i(G(j)+3(N+2))(G(i+1-j)+3(N+2))\\
&\geq\frac{\alpha^2\xi^{i+1}N^2}{iN+i}\sum_{j=1}^ij(i+1-j)+\frac{3\alpha(N+2)\xi iN}{iN+i}\\
&\geq\frac{\alpha^2\xi^{i+1}N^2i(i+1)(i+2)}{6i(N+1)}+\frac{21(N+2)}{4}\geq(i+1)\alpha N\xi^{i+1}+4(N+2),
\end{align*}
\end{subequations}
where the last inequality follows from $\alpha N(i+2)\geq4\alpha N\geq 6N+6$. This shows that $\sum_{j=N}^\infty \beta_jz^{j+1}=\sum_{i=1}^\infty \beta_{i(N+1)-1}(z^{N+1})^i\geq \alpha\xi N\sum_{i=1}^\infty (i+1)(\xi z^{N+1})^i$. The series $\sum_{i=1}^\infty (i+1)(\xi z^{N+1})^i$ has radius of convergence $\xi^{-1/(N+1)}<1$. Hence, $\tilde{r}<1$.

\begin{remark}
\label{rem:fde:1}
When $y$ is analytic at $0$ (the solution given by \cite[Th.2.1]{oberg1971local}), we set $y=\sum_{i=0}^\infty\theta_iz^i$, where $\theta_0$ is a parameter. It can be easily checked that the only rational solutions here are $0$ and $-b/a$. Thus, all other solutions are transcendental. Moreover, there exists a transcendental solution even if $b\neq (N+2)/2$ for any $N\in\mathbb{N}$. The conclusions for the transcendental solutions here are similar to those of Theorem \ref{thm:fde:1}: when $a=0$, the transcendental solutions are single-valued and defined on $D(0,1)$. For $a\neq0$, the transcendental solutions are either single-valued or multivalued. All solutions possess $C(0,1)$ as a natural boundary. The proof is more or less similar to the proof of Theorem \ref{thm:fde:1}. Regarding the cases $\tilde{r}=1$ and $\tilde{r}<1$ when $a\neq0$, the proofs of the existence of both cases, for $b=(N+2)/2$ and, more generally, for $b>0$, are similar to the above discussion. For the remaining values of $b$, we have not yet identified whether $\tilde{r}=1$ or $\tilde{r}<1$.
\end{remark}

We end this section by describing briefly the singularity structure of the solution $y$ with $\tilde{r}<1$ ($y$ can be either analytic or have a pole at $z=0$). From Theorem \ref{subsec:r<1thm:1}, we see that $y$ cannot be single-valued. From the proof of Theorem \ref{thm:fde:1}(5), a stem pole $z_0$ will generate singularities $z_0^{1/2^k}$, and, for some stem, at least one of these singularities is a logarithmic branch point. Assume that $z_1$ is the logarithmic branch point nearest to $0$ on the germ continued from \eqref{eq:fde:1}, denoted by $g_0$. Starting from $z_1$, the points $z_1^{1/2^k}$ are also logarithmic branch points of $g_0$. At $z_1$, infinitely many sheets develop by winding $g_0$ around $z_1$, giving successor sheets $g_i$. These $g_i$ share all branch points with $g_0$. At $z_1^{1/2}$, each $g_i$ creates infinitely many sheets $g_{ij}$ by winding around $z_1^{1/2}$, and the points $z_1^{1/2^{k+1}}$ are all logarithmic branch points of each $g_{ij}$. This description is similar to that in \cite{mahler1981special}, with two sheets replaced by infinitely many sheets. However, it is not clear whether $z_1^{1/2}$ is also branched for these $g_{ij}$. This can be shown for the functional equation \eqref{eq:mahler}; however, there are still limitations for FDEs. Moreover, the stems of the logarithmic branch points may not all be identified, and a stem could possibly appear first on a germ $g_I\neq g_0$.

\section{Singularity structure of special solutions of the q-DE (\ref{eq:intro:8})}
\label{sec:qde}

We now discuss the special solutions of (\ref{eq:intro:8}) that have a pole at $z=0$, where $q\neq0$ is fixed. Theorem \ref{thm:nev:8} and Corollary \ref{cor:nev:1} show that such solutions exist when $|q|\leq1$. The analytic continuation is trivial when $|q|<1$, but requires some discussion when $|q|=1$. The existence of such a solution when $|q|>1$ is proved below. The most interesting case is $|q|>1$, where we show that a transcendental solution must admit branch points. Recall that we seek a solution $y$ with a pole at $0$. Balancing the dominant terms of a Laurent ansatz shows that the pole must be simple: if $y\sim cz^{-p}$ with $p\geq2$, then $by^2(qz)$ is the only term of order $z^{-2p}$, which forces $c=0$. Hence $y$ satisfies
\begin{equation}
\label{eq:qde:1}
y=\frac{\theta_{-1}}{z}+\sum_{i=0}^\infty\theta_iz^i,~\theta_{-1}\neq0.
\end{equation}
Our main results are the following theorems.

\begin{theorem}
\label{thm:qde:1}
Let (\ref{eq:qde:1}) be a formal series solution of (\ref{eq:intro:8}). If $n+1+2q^{n+2}\neq0$ for all $n\geq0$, then (\ref{eq:qde:1}) converges in a punctured neighborhood of $0$. If $n+1+2q^{n+2}=0$ for some $n=N$, then $N$ is the only non-negative integer root, and, under the resonance condition, the series (\ref{eq:qde:1}) again converges in a punctured neighborhood of $0$.
\end{theorem}

\begin{proof}
Since the case $|q|\leq1$ is covered by Theorem \ref{thm:nev:8} and Corollary \ref{cor:nev:1}, it suffices to consider $|q|>1$. Substituting (\ref{eq:qde:1}) into (\ref{eq:intro:8}), we obtain
\begin{equation}
\label{eq:qde:2}
\theta_{-1}=\frac{q^2}{b},~\theta_0=\frac{-aq}{2b},~(n+1+2q^{n+2})\theta_{n+1}+a\theta_n+b\sum_{j=0}^n\theta_j\theta_{n-j}q^n=0,
\end{equation}
for $n\geq0$. Setting $\beta_j=b\theta_j$, we obtain
\begin{equation}
\label{eq:qde:3}
(n+1+2q^{n+2})\beta_{n+1}+a\beta_n+\sum_{j=0}^n\beta_j\beta_{n-j}q^n=0.
\end{equation}
First, we assume that $n+1+2q^{n+2}\neq0$ for all $n\geq0$. Let $V_q=\sup_{n\geq0}\{1,|2+(n+1)/q^{n+2}|^{-1}\}$, which is finite. We prove by induction that $|\beta_j|\leq|\beta_0|C_{j}|a|^jV_q^j|q|^{-j}$. Here, $C_{n}$, $n\geq0$, is the $n$-th Catalan number, defined by $C_{0}=1$ and $C_{n}:=\binom{2n+1}{n}/(2n+1)$; see \cite[Ch.5]{koshy2008catalan}. It is also known that
$\sum_{j=0}^nC_{j}C_{n-j}=C_{n+1}$, which shows that $C_{n}$ is an increasing sequence. For $n=0$, we obtain
\begin{equation*}
\label{eq:qde:4}
\begin{aligned}
|\beta_1|=\frac{1}{2|q|^2}|\beta_0|\left(|a|+\frac{|a||q|}{2}\right)\leq\frac{3|\beta_0|}{4|q|}V_q|a|\leq\frac{|a||\beta_0|}{|q|}V_qC_1.
\end{aligned}
\end{equation*}
From (\ref{eq:qde:3}), we have for $n\geq1$
\begin{align*}
|\beta_{n+1}|&\leq\frac{1}{|q|^{n+2}}V_q\left(|a|C_{n}V_q^n|a|^n|\beta_0||q|^{-n}+|a^n|V_q^nC_{n+1}|\beta_0|^2 \right)\\
&\leq\frac{V_q^{n+1}|a|^{n+1}|\beta_0|}{|q|^{n+1}}\left(\frac{C_{n}}{|q|}+\frac{C_{n+1}}{2} \right)\\
&\leq\frac{V_q^{n+1}|a|^{n+1}|\beta_0|}{|q|^{n+1}}C_{n+1},
\end{align*}
where we use $C_{n+1}=2(2n+1)C_{n}/(n+2)\geq2C_{n}$ for $n\geq1$.
Hence, $\sum_{j=0}^\infty|\beta_jz^j|\leq|\beta_0|\sum_{j=0}^\infty |aV_qz/q|^jC_j$ converges within $|4aV_qz/q|<1$ \cite[p.120]{koshy2008catalan}.

When $n+1+2q^{n+2}=0$, we will show at the end that there exists at most one non-negative integer root $N$. Under the assumption of the resonance condition, if there is still a formal series (\ref{eq:qde:1}), we will show that it is still a Laurent series. Here, $\theta_N$ is a parameter. We only need to alter the definition of $V_q$ to $V_q=\sup_{n\geq0,~n\neq N}\{1,|2+(n+1)/q^{n+2}|^{-1},|\beta_N||q|/(|\beta_0a|)\}$, which shows that $|\beta_N|\leq |\beta_N|C_{N}\leq|\beta_0||aV_q|^NC_N|q|^{-N}$ and the proof above remains valid.

Now we show that $N$ is unique. First, $0$ is a root iff $2q^2+1=0$, and $1$ is a root iff $q^3+1=0$. For $|q|>1$, we may assume that $n\geq2$. Suppose that $N$ and $N+N_1$ are both positive integer roots. We find that $N+1+2q^{N+2}=N+N_1+1+2q^{N+N_1+2}=0$, which leads to $(N+N_1+1)^{N+2}2^{N_1}+(-(N+1))^{N+N_1+2}=0$.
So both $N+1$ and $N_1$ must be even. Let $N+1=2p$ and $N_1=2k$; then we have $(p+k)^{2p+1}=p^{2p+2k+1}$, which is equivalent to $F(p)=F(p+k)$ for a function $F(x):=\ln x/(2x+1),~x\geq2$. However, $F'(x)<0$ for $x\geq3$. We checked numerically that $F(n_1)\neq F(n_2)$ for distinct positive integers $n_1,n_2\in[2,6]$ and that $F(2)>F(6)$. Hence, if a positive integer root $N$ exists, it is unique.
\end{proof}

\begin{theorem}
\label{thm:qde:2}

Let $y$ be the maximal analytic continuation of the Laurent series solution (\ref{eq:qde:1}) of (\ref{eq:intro:8}). Then we have the following.
\begin{enumerate}
    \item If $|q|\neq1$ and $a\neq0$, then a non-constant rational solution occurs only for $q=2$, namely $y=(4-az)/(bz)$; moreover, for $q=2$ the solution is always $y=(4-az)/(bz)$.
    \item If $2q^2+1=0$, then $a=0$, and $y$ is either $\theta_{-1}/z$ or a transcendental meromorphic function. For all other $q$ with $|q|<1$ and $a\neq0$, $y$ is transcendental and meromorphic.  These solutions have only one pole, at $z=0$.
    \item Suppose that $a=0$. If $n+1+2q^{n+2}\neq0$ for all $n\geq2$, then $y=\theta_{-1}/z=q^2/(bz)$ is rational. If $n+1+2q^{n+2}=0$ for some $n=N\neq1$, then $y$ is either $\theta_{-1}/z$ or transcendental (and meromorphic if $|q|<1$). The case $N=1$ is included in Case (4).
    \item Let $a$ be arbitrary, and suppose that $q$ is a primitive $m$-th root of unity. Then (\ref{eq:intro:8}) reduces to a quadratic system in $m$ variables. If $m=2$, the general solutions are in the Class $W$, and so is $y$. In the remaining cases $m\geq3$, all meromorphic solutions are in class $W$. Furthermore, when $m=6$, we have $a=0$ and $y=\theta_{-1}/z$. The class $W$ is defined, and this case is proved, in Section \ref{subsec:qde:2}.
    \item When $|q|=1$, $a\neq0$ and $q$ is not a root of unity, $y$ is meromorphic on $D(0,r_q)$ with $C(0,r_q)$ as a natural boundary, where $r_q$ is the radius of convergence of the analytic part of (\ref{eq:qde:1}). Moreover, $r_q$ has to be positive and finite.
    \item If $|q|>1$, $q\neq2$, $a\neq0$ and $n+1+2q^{n+2}\neq0$ for all $n$, then $y$ is transcendental but not meromorphic.
\end{enumerate}
\end{theorem}

In Case 4 above, when $m\geq3$ and $m\neq6$, we do not know whether $y$ is transcendental or meromorphic.
In Case 6, $y$ defines a Riemann surface over $\mathbb{C}$, whose branch points are described in Section \ref{subsec:qde:1}. When $n+1+2q^{n+2}=0$ for some $n$, the situation is the same; however, we conjecture that $a=0$ there.

\begin{proof}
Now we prove Case 1. Recall that $|q|\neq1$; it can be checked that if $z_0\neq0$ is a pole of $y$, then we obtain a sequence of poles $\{z_0q^n,n\geq0\}$ of $y$. Thus, if $y$ is rational, then it has only one pole, at $z=0$. Let $y=P(z)/z$ for some polynomial $P$; then, by substituting into (\ref{eq:intro:8}), we obtain $zP'-P+azP+bP^2(qz)/q^2=0$. If $\deg P=p$, then it is easy to see that $p=1$. Thus, $y=\theta_{-1}/z+\theta_0$. The recurrence relation (\ref{eq:qde:2}) shows that $q(2q^2+1)\theta_1=b\theta_0^2(2-q)$. If $2q^2+1=0$, then we obtain $\theta_0=0$ and so $a=0$, i.e., $y=q^2/(bz)$. If $2q^2+1\neq0$ and $q\neq2$, then $\theta_0=0$ and so $a=0$, and we obtain the same rational solution. We can obtain a different rational solution by setting $q=2$, and we find that $y=\theta_{-1}/z+\theta_0=(4-az)/(bz)$. It is easy to see that for $q=2$, we obtain $\theta_i=0$ for $i\geq1$ and so $y=(4-az)/(bz)$.

In Case 2, the condition $2q^2+1=0$ yields the resonance condition $a=0$, and $\theta_1$ is free. If $\theta_1=0$, we find that $\theta_i=0$ and $y=\theta_{-1}/z$. For $\theta_1\neq0$, Case 1 shows that $y$ is transcendental. For the remaining $q$ with $|q|<1$, we obtain $n+1+2q^{n+2}\neq0$ for all $n$. Case 1 again shows that $y$ is transcendental. Since $|q|<1$, $y$ is meromorphic. It is easy to see that $z=0$ is the only pole of $y$ by arguing as in Case 1.

When $a=0$, we find successively from (\ref{eq:qde:2}) that $\theta_i=0$ for $i\geq0$, unless $n+1+2q^{n+2}=0$ for some $n$. If $N\neq1$ is a root of $n+1+2q^{n+2}=0$, then $\theta_N$ is free. If $\theta_N=0$, we again obtain $y=\theta_{-1}/z$; otherwise, $y$ is transcendental by Case $1$. When $N=1$, we obtain $q=-\omega$, where $\omega$ is any root of $\omega^3=1$, and this case is included in Case 4.

Case 4 is proved in Section \ref{subsec:qde:2}.

When $|q|=1$ and $q$ is not a root of unity, arguing as in Case 1 shows that any meromorphic solution $y$ admits only one pole. In this case, we also obtain $2m(r,y)=m(r,y^2(qz))\leq m(r,y)+S(r,y)$. Hence, the only meromorphic solution here is the rational solution with one pole. We again will only obtain $y=\theta_{-1}/z$ and $a=0$. For $a\neq0$, the solution is not meromorphic. This means that the analytic part of (\ref{eq:qde:1}) has a radius of convergence $r_q$, with at least one singular point $z_1\in C(0,r_q)$. However, the dense set of singular points $\{z_1q^n,~n\geq0\}$ shows that $C(0,r_q)$ is a natural boundary. (If $y$ is singular at $z_1$, then it is singular at $qz_1$: otherwise $y^2(qz)$ would be analytic near $z_1$, and then $y$ would be analytic near $z_1$ as well, because $y'+ay=-by^2(qz)$ is a linear first-order equation for $y$.)

Finally, we arrive at the case $|q|>1$. Based on Case 1, we assume that $q\neq2$ and $a\neq0$. We show that (\ref{eq:qde:1}) is not meromorphic. Here, $y$ has either one pole (at $z=0$) or infinitely many poles as shown in Case 1. In the latter case $y$ is not meromorphic. This is because if $z_1\neq0$ is a pole, then the poles $q^{-n}z_1$ converge to $0$. Hence, $y$ has only one pole. Moreover, $2m(r,y)\leq2m(r|q|,y)=m(r,y^2(qz))\leq m(r,y)+S(r,y)$; thus, $m(r,y)=S(r,y)$. The case where $y$ has only one pole is the rational solution mentioned in Case 1, corresponding to $a=0$. Hence, when $a\neq0$, $y$ is not meromorphic, and it must admit a branch point on $C(0,r_q)$, where $r_q$ is the radius of convergence of the analytic part of (\ref{eq:qde:1}). More precisely, let $w_0\in C(0,r_q)$ be a singular point of $y$. Since $|q|>1$, the point $w_0/q$ lies inside the disk of convergence, so $h(z):=-(y'(z)+ay(z))/b$ is analytic near $w_0/q$, and (\ref{eq:intro:8}) gives $y^2(qz)=h(z)$ there. Hence $y(\zeta)=\pm\sqrt{h(\zeta/q)}$ near $\zeta=w_0$, which is analytic unless $h$ has a zero of odd order at $w_0/q$. Therefore every singular point $w_0$ of $y$ on $C(0,r_q)$ is a quadratic branch point, and $y'+ay$ has a zero of odd order at $w_0/q$. We end this case with a remark on the resonance condition for the resonance $N$ given by $N+1+2q^{N+2}=0$. It is easy to find that $\theta_i=b^i\theta_0^{i+1}R_i(q),~i<N$, where $R_i$ are rational functions. The resonance condition obtained from (\ref{eq:qde:2}) has the form $b^{N+1}\theta_{0}^{N+2}P_N(q)=0$ for some polynomial $P_N$. If $P_N=0$, we would obtain $y$ as a transcendental solution. However, we believe that $P_N\neq0$ for all $N$, which leads to $\theta_0=a=0$; we verified this computation in Mathematica for $N\leq15$.
\end{proof}

\subsection{The nature of the branch points in Case 6}
\label{subsec:qde:1}
We now describe the structure of the branch points of the transcendental solution $y$ when $|q|>1$ and $q\neq2$. As shown in Theorem \ref{thm:qde:2}, $y$ must admit a branch point on $C(0,r_q)$, the circle of convergence of the analytic part of (\ref{eq:qde:1}). Let $z_0\in C(0,r_q)$ be a branch point (there may be more than one on the circle). Then $y'+ay$ has a zero of odd order at $z_0/q$, and $z_0$ is a quadratic branch point of $y$ (see the proof of Theorem \ref{thm:qde:2}, Case 6). We denote by $y_0$ the sheet containing (\ref{eq:qde:1}) and by $y_1$ the other Riemann sheet connected with $y_0$ at $z_0$. Moreover, $L[y_0]=y_i^2(qz)$, where $L[y]:=-(y'(z)+ay(z))/b$ and so $y_0+y_1=0$. Then on $y_i$, we have a branch point of fourth order. To see the fourth-order branching at $qz_0$, note that $y'+ay$ has a zero of odd order at $z_0/q$, say $2n+1$. Then $ y_0(z)=c\sqrt{(z-z_0)^{2n+1}}+\cdots$ for some constant $c\neq0$. Thus, we see that at $y_0'(z)+ay_0(z)=\frac{(2n+1)c}{2}\sqrt{(z-z_0)^{2n-1}}+\cdots$. Hence, $y_i^2(qz)=\frac{(2n+1)c}{2b}\sqrt{(z-z_0)^{2n-1}}+\cdots$, which gives 
\[
y_i(\zeta)=C\sqrt[4]{(\zeta-qz_0)^{2n-1}}+\cdots
\]
about $\zeta=qz_0$ for some constant $C\neq0$. At $qz_0$, $y_i$ glue to one another with other two sheets $y_{1i}$ obtained by solving $L[y_1](z)=y_{1i}^2(qz)$; however, the order of how they glue requires further analysis. We also note that $L[y_1]=-L[y_0]$ and so $y_i^2(qz)=y_{1i}^2(qz)$. Thus, $y_0=-y_1=\sqrt{-1}y_{1i}$ (all branch choices) and they all share the same branch points. In other words, $y_{1i}$ have a quadratic branch point glueing at $z_0$. Repeating the argument, we obtain that at $q^{n-1}z_0$, $y_i$ is branched of order $2^{n}$. All new $n$-generation sheets $y_{i_n}$ (these are the $2^{n-1}$ new sheets appear from the branching arguments at $q^{n-1}z_0$) satisfy $y_0=\sqrt[2^n]{-1}y_{i_n}$ (all branch choices). Hence, we see that all sheets share the same branch points $q^{n-1}z_0$ of the same order $2^{n}$ with the first $n$-th generation sheets glue together at $q^{n-1}z_0$, and the new $n$-th generation sheets mimic the branch point structure (and how they glue) at $q^kz_0,~k\leq n$ from the first $(n-1)$-th generation sheets (see Figure \ref{fig:qde:1}). 
Thes description have a slight difference from the singularity structure studied in \cite{halburd2025extensionanalyticsolutionsfirstorder} regarding the points $q^kz_0,~k\leq n$ of the $n$-th generation sheets.

What remains to be complete is to determine all stems $\tilde{z}_0$; these are the points corresponding to the odd-order zero of $y'+ay$ at $\tilde{z}_0/q$ and the expansions do not need to be as the same as that at $z_0$. Once $\tilde{z}_0$ are determined, the description of the branch points $q^n\tilde{z}_0$ is the same as above (Figure \ref{fig:qde:1}); all the sheets appear from the arguments of $\tilde{z}_0$ are still the above sheets which follows from the relations $y_0=-y_1=\sqrt{-1}y_{1i}=\cdots$. However, we cannot determine all the stems in this paper (see Section \ref{sec:disc}). 

\figqDEOne



\subsection{Meromorphic solutions when $q$ is a root of unity}
\label{subsec:qde:2}
In this subsection, we prove Theorem \ref{thm:qde:2}(4). Class $W$ consists of the elliptic functions and their degenerations, that is, rational functions of $e^{az}$ ($a\in\mathbb{C}$) and rational functions of $z$ (see \cite{eremenko1982meromorphic}). A meromorphic solution of an algebraic differential equation has the \emph{finiteness property} if there are only finitely many distinct formal Laurent series solutions at its poles (up to translation of the pole). 

Let $q$ be a primitive $m$-th root of unity with $m\neq6$. Then (\ref{eq:intro:8}) can be written as a quadratic system in the variables $x_i(z)=y(q^iz)$, $i=0,\dots,m-1$ (with indices modulo $m$):
\begin{equation}
\label{eq:qde:5}
    x_i'(z)/q^i+ax_i(z)+bx_{i+1}^2(z)=0.
\end{equation}
If $y$ is meromorphic, then by definition $T(r,x_i)=T(r,x_j)$ and $m(r,x_i)=m(r,x_j)$ for all $i,~j$. Moreover, (\ref{eq:intro:8}) shows that $m(r,y)=S(r,y)$ and so $m(r,x_i)=S(r,x_i)$ for all $i$. If $y$ has only one pole, at $z=0$, then we obtain $T(r,y)=\ln r+S(r,y)$. This means that $y=\theta_{-1}/z+\theta_0$, and by substituting into (\ref{eq:intro:8}), we find that this occurs if and only if $a=0$, with $y=q^2/(bz)$. When $a\neq0$, we cannot say more about the transcendence or meromorphicity of $y$ in general. However, the Laurent expansions of the solutions of (\ref{eq:qde:5}) at poles $z_0\neq0$ give the following information on the resonances. Writing $x_i=x_{0,i}/t+x_{1,i}+\cdots$ with $t=z-z_0$, we obtain
\begin{equation}
\label{eq:qde:6}
    x_{0,i}=q^{i}bx_{0,i+1}^2,\qquad \prod_{i=0}^{m-1}x_{0,i}=q^{-\frac{m(m-1)}{2}}b^{-m}.
\end{equation}
Using (\ref{eq:qde:6}), we find that the coefficient matrix of the $x_{n,i}$ has determinant 
\[
q^{-\frac{m(m-1)}{2}}\left((n-1)^m+(-1)^{m-1}2^m\right).
\]
When $m$ is odd, there are no non-negative integer resonances. Hence, the expansions around the poles of $x_i$ are unique; so $x_i$ has the finiteness property, and \cite[Theorem 3, third case]{eremenko1982meromorphic} shows that the meromorphic solutions $x_i$ are in the Class $W$; see also \cite[Lemma 3.5]{meng2024meromorphicsolutions3dlotkavolterra}. However, when $m$ is even, there is exactly one positive integer resonance, at $n=3$, and we believe that (\ref{eq:qde:5}) has a first integral. So far, we have constructed it only for the case $m=2$; for even $m\geq4$, we have not found one, and instead we construct small functions below. Now we investigate the case $m=2$ (so $q=-1$). The conserved quantity is given by $x_0^3+x_1^3+3ax_0x_1/b=\mathcal{H}$. The Painlev\'e test shows that there are three types of pole, each of which is simple. The residues of the poles for $x_0$ and $x_1$ are $\omega b^{-1}$ and $-\omega^2 b^{-1}$, respectively, where $\omega$ can be any root of $\omega^3=1$. The general solutions $x_0$ and $x_1$ can be found from the ans\"atze in \cite[§7.5.2]{armitage2006elliptic}. We choose the parameter corresponding to the movable poles so that the solution $y$ coincides with (\ref{eq:qde:1}). We find the following cases:
\begin{equation*}
(y,a)=\left(\frac{1}{bz},0\right),~\left(\frac{\pm\mathrm{i}\sqrt{3}a}{b(e^{\pm\mathrm{i}\sqrt{3}a z}-1)}+\frac{a}{2b}\pm\frac{\mathrm{i}\sqrt{3}a}{2b},a\right),
\end{equation*}
corresponding to $\mathcal{H}=a^3/b^3$; for $\mathcal{H}\neq a^3/b^3$, $y$ is an elliptic function (we omit the expression).
Finally, when $m=6$, we have $q=-\omega$ and $n+1+2q^{n+2}=0$ at $n=1$, with the resonance condition $a\theta_0=0$. Thus, we obtain $a=0$ and $y=\theta_{-1}/z$.

For even $m\geq4$ and $m\neq6$, we will show that all meromorphic solutions are in class $W$ by constructing small functions. We set $h=m/2$ and define
\begin{equation}
    F_k:=x_kx_{k+h}+\frac{bq}{a(2q-1)}(x_kx_{k+h+1}^2+x_{k+1}^2x_{k+h}).
\end{equation}
We can check that each $F_k$ is analytic at each pole, and thus the $F_k$ are entire functions. Since $m(r,x_i)=S(r,x_i)$, we obtain that $m(r,F_k)=S(r,x_i)$. These functions are small entire functions, with the exception of $z=0$. For the pole type arising in the above discussion, there is a resonance parameter at $n=3$. So we expand $F_k$ at each pole and obtain the following expansions, where we assume that $x_{3,0}$ is the resonance parameter.
If $m\equiv0 \pmod 4$, then we have the following expansion
\begin{equation}
\label{eq:qde:7}
F_k=x_{0,k}x_{0,k+h}\left\{F_{k,0}+\frac{12(-1)^k}{3-2q}\left[\frac{x_{3,0}}{x_{0,0}}-F_{k,1}\right](z-z_0)+O\big((z-z_0)^2\big)\right\},
\end{equation}
and if $m\equiv2 \pmod 4$, then
\begin{equation}
\label{eq:qde:8}
F_k=x_{0,k}x_{0,k+h}\left\{F_{k,0}-\frac{6(-1)^kq^{1-k}}{a(2q-1)}\left(\frac{x_{3,0}}{x_{0,0}}-F_{k,1}\right)+O\big((z-z_0)^2\big)\right\},
\end{equation}
where
\[
F_{k,0}:=\frac{a^2(q-1)(2q-1)^2q^2}{4q^2(2q^2+1)(q^2-q+1)},\qquad
F_{k,1}:=\frac{a^3(q-1)(2-q)}{8q(1+2q^2)(q^2-q+1)}.
\]
Assume that $x_{3,0}$ has infinitely many choices for at least one pole type. However, from the expansions, we find that when $m\equiv0~\mod4$, we have $N(r,x_i)\leq N(r,1/(F_k-F_{0,k}))=S(r,x_i)$, proving that $F_k=F_{0,k}$ and that the coefficient of $z-z_0$ determines $x_{3,0}$ uniquely. In the latter case, we obtain $F_k'=0$, so $F_k$ is also a constant and $x_{3,0}$ is uniquely determined. Hence, there are only finitely many choices of $x_{3,0}$ over all poles, and following the argument of \cite[Th.3]{eremenko1982meromorphic} (see also our later work \cite[Lemma 3.5]{meng2024meromorphicsolutions3dlotkavolterra}), we obtain that $x_i$ is in class $W$. When there are only finitely many poles, then $N(r,x_i)=O(\ln r)$ and so $T(r,x_i)=O(\ln r)$, proving that $x_i$ is rational. Thus, all meromorphic solutions are in Class $W$.

\begin{remark}
    We would like to remark that even in the case $a=0$, the meromorphic solutions are still in Class $W$. When $m$ is odd, the conclusion remains the same, as the argument does not depend on whether $a=0$. When $m\neq2$ is even, we construct the following small functions
    \[
    W_{ij}=x_ix_j'-x_jx_i'.
    \] 
    At each pole $z_0$, we find the following expansion
    \[
    W_{ij}=3\xi x_{0,i}x_{0,j}((-1)^j-(-1)^i) + O((z-z_0)^3),
    \]
    where $\xi$ is the resonance parameter. If $i,j$ have the same parity, then $W_{ij}=0$ shows that $x_i=K_{i,j}x_j$ for some constants $K_{i,j}$. If $i,j$ have opposite parity, then $W_{ij}$ is a constant and $\xi$ is uniquely determined. Hence, either all resonance parameters are uniquely determined, which would lead to Class $W$ meromorphic solutions, or $x_i=K_{i,j} x_j$ for all $i,j$; substituting this into the system of equations yields the Riccati equation $x_i'/q^i+ax_i+bx_i^2/K_{i,i+1}^2=0$, which gives only Class $W$ solutions. Hence, all meromorphic solutions are in Class $W$, which concludes the proof of Case 4.
\end{remark}

\section{Discussion}
\label{sec:disc}

For equation (\ref{eq:intro:7}), our results leave a gap for certain values of the parameter $\theta_N$, equivalently of $\beta_N=-a\theta_N$, namely those not covered by Sections \ref{subsec:fde:1} ($|\beta_N|\leq1$) and \ref{subsec:fde:2} ($\beta_N\geq\alpha\xi N+4(N+2)$), and for some $a$ and $b$. We believe that this gap can be closed. When the radius of convergence is less than $1$, the Riemann surface has infinitely many sheets (Theorem \ref{thm:fde:1}(5)); however, we do not know at which generation the first logarithmic branch point appears. Another interesting problem in that case is to determine all the stems lying on the sheet $y_0$, and, even more interestingly, whether a delayed stem can occur. The question about the stems can also be asked for equation (\ref{eq:intro:8}) when $|q|>1$. This limitation lies in the fact that for purely functional equations (such as in \cite{mahler1981special,halburd2025extensionanalyticsolutionsfirstorder}), detecting the stems and singularities depend entirely only on the first term of a series expansion. However, for FDEs, we may need a whole series. This would be an interesting topic as it is possible that certain FDEs admit the property that we can describe its stems and singularity structure completely.

In the case $\tilde{r}=1$ for equation (\ref{eq:intro:7}), we have not yet found the lower order of $y$. It would be interesting if $y$ is unbounded and of class smaller than $\ln\frac{1}{1-r}$. We expect that deeper understanding of Nevanlinna theory on the unit disk can be used to prove these results. This could potentially yield further application of Nevanlinna theory on the unit disk to study FDEs.

In Section \ref{sec:fde}, we only considered solutions of (\ref{eq:intro:7}) with a simple pole at $0$. Unlike Mahler's equation (\ref{eq:mahler}), where poles of higher order can be reduced to the simple case by composing with $z^p$ \cite{mahler1981special}, a Laurent ansatz $y=cz^{-p}+\cdots$ with $p\geq2$ for (\ref{eq:intro:7}) leads to a recurrence relation whose formal solution has factorially growing coefficients, so the convergence of the analytic part is unclear. Once such convergence is established, we expect the singularity structure to be described as in the case of a simple pole, similarly to Mahler's equation \cite{mahler1976class,mahler1981special}.

Several questions about (\ref{eq:intro:8}) also remain open. When $|q|>1$ and $N+1+2q^{N+2}=0$ for some $N$, the resonance condition takes the form $b^{N+1}\theta_0^{N+2}P_N(q)=0$ for a polynomial $P_N$ (see the proof of Theorem \ref{thm:qde:2}). We conjecture that $P_N\neq0$ for all $N$, so that the resonance forces $a=0$; we have verified this in Mathematica for $N\leq15$. However, it would be interesting if we can employ arithmetic tools to prove it analytically.

\section*{Declaration of AI Use}
Most of the results presented in this paper were obtained, without the use of AI, as part of the author's PhD thesis \cite[Ch.5,6]{meng2026application} at University College London. Claude (Anthropic) was used to improve the language and presentation, and to check for errors. It also pointed out that the proof of Theorem \ref{thm:nev:9} in \cite{meng2026application} omitted the case $\rho=0$, for which the author had obtained a proof in an unpublished note but had inadvertently left it out of the thesis. It also highlighted an issue concerning the condition $o(T(r,y))$. The proof in Section \ref{subsec:r<1single} is AI-assisted: the author expected that the proof could be done using the rescaling lemma, and Claude gave a proof using Nevanlinna theory on the unit disk such as Gronwall's inequality (Lemma \ref{subsec:r<1characteristicN,T}), scale-invariant form \eqref{subsec:r<1rescalingeq:1} (Lemma \ref{subsec:r<1rescaling}),approximating poles in a small scale (Lemma \ref{subsec:r<1numberofpoles}), and area estimates (Lemma \ref{thmorderr=1}). The author put up all the details together, made them rigorous, and rewrote all proofs in his own words. The author has read all proofs and is responsible for any mistakes.

\section*{Acknowledgements}
The author would like to thank Professor Rod Halburd and Dr.~Bishal Deb for useful comments, and Professor Rod Halburd and Professor Qingping Liu for their support and encouragement. This work was supported by the National Natural Science Foundation of China (NNSFC) (Grant Nos.~12571272 and 12171474).

\appendix

\section{An estimate for compositions of meromorphic functions}
\label{sec:appB}

The Valiron--Mohon'ko theorem \ref{thm:nev:7} implies that if $y$ is rational and $g$ is meromorphic, then $T(r,y\circ g)=(\deg y)\,T(r,g)+O(1)$. If instead $y$ is transcendental meromorphic, then $y\circ g$ is meromorphic whenever $g$ is entire. When $g$ is a polynomial of degree $\mu\geq2$ and $y$ is transcendental meromorphic, Jank and Volkmann \cite[§14]{jank1985einfuhrung} (see also \cite{rieppo2007class,fletcher2009meromorphic}) proved that there exist positive constants $d_1$ and $d_2$ such that
\begin{subequations}
\label{eq:appB:1}
\begin{align}
\label{eq:appB:2}
& N(r^\mu d_1,a,y)-O(1)\leq N(r,a,y\circ g)\leq N(r^\mu d_2,a,y)+O(1),\\
\label{eq:appB:3}
& (1-o(1))T(r^\mu d_1,y)\leq T(r,y\circ g)\leq (1+o(1))T(r^\mu d_2,y).
\end{align}
\end{subequations}
In fact, the bounded $o(1)$ can be replaced by $O(1)$, as shown in \cite[Satz 14.1, 14.4]{jank1985einfuhrung}: by choosing $d_1,d_2>0$ such that $d_1r^\mu\leq M(r,g)\leq d_2r^\mu$, we obtain
\begin{equation}
    \label{eq:appB:4}
    T(r^\mu d_1,y)-K_1\leq T(r,y\circ g)\leq T(r^\mu d_2,y)+K_2
\end{equation}
for some constants $K_1,K_2$. 

For the rest of this appendix, $g$ is a transcendental entire function, and
\[
M(r,g)=\max_{|z|=r}|g(z)|
\]
denotes its maximum modulus. P\'olya \cite{polya1926integral} proved that if $y$ is a transcendental entire function, then $M(r,y\circ g)\geq M(AM(r/2,g),y)$ for some constant $A>0$. This was later improved by Clunie \cite{clunie1955maximum} to
\begin{equation}
\label{eq:appB:5}
M(r,y\circ g)\geq M((1+o(1))M(r,g),y).
\end{equation}
A sharper bound, also due to Clunie \cite{clunie1970composition}, states that if $0<\alpha<1$ and $g(0)=0$, then $M(r,y\circ g)\geq M((1-\alpha)^2M(\alpha r,g)/(4\alpha),y)$.

In terms of the Nevanlinna characteristic, the corresponding estimates for a transcendental entire function $y$ can be found in \cite{clunie1970composition} (see also \cite[pp.51--54]{hayman1964meromorphic}):
\begin{equation}
\label{eq:appB:6}
\lim_{r\to\infty}\frac{T(r,y\circ g)}{T(r,y)}=\infty,\qquad \lim_{r\to\infty}\frac{T(r,y\circ g)}{T(r,g)}=\infty.
\end{equation}
In the same paper, Clunie also proved that, for a transcendental meromorphic function $y$,
\begin{equation}
\label{eq:appB:7}
\limsup_{r\to\infty}\frac{T(r,y\circ g)}{T(r,y)}=\infty,\qquad \lim_{r\to\infty}\frac{T(r,y\circ g)}{T(r,g)}=\infty.
\end{equation}
In fact, for any $K>0$, the set of $r$ with $T(r,y\circ g)\geq KT(r,y)$ has infinite measure.\footnote{This set contains a sequence of intervals $[a_n,b_n]$ with $b_n-a_n\to\infty$, so it can be combined with the LOTLD, whose exceptional set has finite measure.} The $\limsup$ in (\ref{eq:appB:7}) cannot be replaced by a limit in general, since Clunie constructed an example with $\liminf_{r\to\infty}T(r,y\circ g)/T(r,y)=0$; however, it can be replaced by a limit if $y$ or $g$ has finite order.

We now prove the following relation, which is used in the proof of Theorem \ref{thm:nev:9}:
\begin{equation}
\label{eq:appB:8}
\limsup_{r\to\infty}\frac{T(r,y\circ g)}{T(r+\frac{1}{T(r,y\circ g)},y)}=\infty,
\end{equation}
The argument is a slight modification of Clunie's proof of \cite[Lemma 1, pp.82--85]{clunie1970composition}. Let $y$ be a transcendental meromorphic function and let $K>0$. There exist $R_0>0$ and an increasing sequence $R_n\to\infty$ such that, for $n\geq1$, all $r$ with $R_n\leq r\leq R_n^2$ and all $\omega$ with $R_0\leq|\omega|\leq r$, we have $n(r,1/(g-\omega))>K$. We may choose a value $a$ such that $N(r,a,y\circ g)=(1+o(1))T(r,y\circ g)$ and $N(r,a,y)=(1+o(1))T(r,y)$ (see \cite{ahlfors1930satz}, \cite[p.276]{nevanlinna1970analytic} and \cite[p.9]{hayman1964meromorphic}), and we may assume that $a=0$. Then, for $R_n^2/2+1\leq r\leq 9R_n^2/10$,
\begin{equation*}
    n(r,1/(y\circ g))\geq K\big(n(r,1/y)-n(R_0,1/y)\big),
\end{equation*}
and hence
\begin{align*}
N(r,1/(y\circ g))&\geq K\int_{R_n}^r\frac{n(t,1/y)}{t}\,dt+O(\ln R_n)\\
&\geq K\big(N(r,1/y)-N(R_n,1/y)\big)+O(\ln R_n).
\end{align*}
Thus $T(r,y\circ g)\geq (K+o(1))\big(T(r,y)-T(R_n,y)\big)$.

Next, we take $r$ in $[R_n^2/2+1,\,9R_n^2/10]$ of the form $r=R_n'+1/T(R_n',y\circ g)$, outside the exceptional set in Borel's lemma \cite[Lemmas 1.1 and 2.1]{halburd2010nondecreasing}: for any positive non-decreasing function $F$,
\begin{equation}
\label{eq:appB:9}
F(r+1/F(r))<2F(r)
\end{equation}
outside a set of finite linear measure. Such a choice is possible, since $9R_n^2/10-R_n^2/2-1\geq R_n^2/3$ for all large $n$. Applying (\ref{eq:appB:9}) with $F(r)=T(r,y\circ g)$, we obtain
\begin{equation*}
    \begin{aligned}T\Big(R_n'+\frac{1}{T(R_n',y\circ g)},y\circ g\Big)\geq{}& (K+o(1))\Big(T\Big(R_n'+\frac{1}{T(R_n',y\circ g)},y\Big)-T(R_n,y)\Big).\end{aligned}
\end{equation*}
By (\ref{eq:appB:9}), $T(R_n'+\frac{1}{T(R_n',y\circ g)},y\circ g)<2T(R_n',y\circ g)$, and thus
\begin{equation*}
    T(R_n',y\circ g)\geq\frac{K}{2}\left(T\left(R_n'+\frac{1}{T(R_n',y\circ g)},y\right)-T(R_n,y)\right).
\end{equation*}
By Theorem \ref{thm:nev:4}, $(2+o(1))T(R_n,y)\leq T(R_n^2/2,y)\leq T(R_n'+\frac{1}{T(R_n',y\circ g)},y)$, which yields
\begin{equation*}
    T(R_n',y\circ g)\geq\frac{K}{5}T\left(R_n'+\frac{1}{T(R_n',y\circ g)},y\right)
\end{equation*}
Hence $\liminf_{n\to\infty} T(R_n',y\circ g)/T(R_n'+1/T(R_n',y\circ g),y)\geq K/5$. Since $K$ is arbitrary, this proves (\ref{eq:appB:8}).

\bibliographystyle{abbrv}
\bibliography{bibliography3}

\end{document}